\documentclass{article}

\usepackage[T1]{fontenc}
\usepackage[utf8]{inputenc}
\usepackage{lmodern}
\usepackage{amsmath,amssymb,amsthm,mathtools}
\usepackage{enumitem}
\usepackage{booktabs}
\usepackage{array}
\usepackage{geometry}
\usepackage{microtype}
\usepackage{hyperref}
\usepackage[nameinlink,noabbrev]{cleveref}

\hypersetup{
  colorlinks=true,
  linkcolor=blue,
  citecolor=blue,
  urlcolor=blue,
  pdftitle={Residual Compactness and Hofmann--Mislove Type Duality in Sober Convex Spaces}
}

\newtheorem{theorem}{Theorem}[section]
\newtheorem{proposition}[theorem]{Proposition}
\newtheorem{lemma}[theorem]{Lemma}
\newtheorem{corollary}[theorem]{Corollary}

\theoremstyle{definition}
\newtheorem{definition}[theorem]{Definition}
\newtheorem{example}[theorem]{Example}

\theoremstyle{remark}
\newtheorem{remark}[theorem]{Remark}

\newcommand{\Id}{\operatorname{Id}}
\newcommand{\Idp}{\operatorname{Id}_{+}}
\newcommand{\co}{\operatorname{co}}
\newcommand{\Res}{\operatorname{Res}}
\newcommand{\OFilt}{\operatorname{OFilt}}
\newcommand{\Low}{\operatorname{Low}}
\newcommand{\Up}{\operatorname{Up}}
\newcommand{\Fin}{\operatorname{Fin}}
\newcommand{\K}{\operatorname{K}}
\newcommand{\SC}{\operatorname{SC}}
\newcommand{\SO}{\operatorname{SO}}
\newcommand{\MCRP}{\mathrm{MCRP}}

\newcommand{\DRC}{\mathrm{DRC}}
\newcommand{\FRG}{\mathrm{FRG}}
\newcommand{\J}{\operatorname{J}}

\newcommand{\LCoc}{\mathsf{LCoc}}
\newcommand{\Kc}{\mathsf{K}_{\mathrm{cc}}}
\newcommand{\KSys}{\mathsf{KSys}}
\newcommand{\Kdown}[1]{\langle #1\rangle_{\mathrm{cc}}}
\newcommand{\Hfam}{\mathsf{H}}
\newcommand{\tauI}{\tau_{I}}

\title{\bfseries Residual Compactness and Hofmann--Mislove Type Duality\\in Sober Convex Spaces}
\author{Wei Yao$^{a}$,\ Yueli Yue$^{b}$\\ $^a$Nanjing University of Information Science and Technology\\ $^b$ Ocean University of China}
\date{}

\begin{document}
\maketitle

\begin{abstract}
We develop a three-level Hofmann--Mislove theory for sober convex spaces in the sense of abstract convexity.  Let $(X,\mathcal C)$ be a sober convex space and let $P=(X,\leq_{\mathcal C})$ be its specialization join-semilattice.  By the representation theorem for sober convex spaces, $\mathcal C$ is naturally identified with the ideal lattice $\Id(P)$.

The first level is a direct convex analogue of the first Hofmann--Mislove correspondence.  We prove that lower co-compact subsets of $X$ correspond exactly to the nonempty families of convex sets which are Scott closed in $(\mathcal C,\subseteq)$ and Scott open in $\mathcal C^{\mathrm{op}}$.  These families need not be filters, and the represented lower co-compact subsets need not themselves be convex.

The second level becomes available precisely when $\mathcal C^{\mathrm{op}}$ is continuous, equivalently when $\mathcal C$ is bi-algebraic.  In that case the co-compact convex subsets
\[
 \Kc(X)=\{K\in\mathcal C:K\text{ is co-compact}\}
\]
are exactly the compact elements of $\mathcal C^{\mathrm{op}}$.  We form the geometric domain $\KSys(X)$ of all nonempty directed lower systems of members of $\Kc(X)$, ordered by inclusion.  The second convex Hofmann--Mislove theorem gives the geometric dual pair
\[
 \mathcal C^{\mathrm{op}}
 \cong
 \OFilt(\KSys(X)),
 \qquad
 \KSys(X)
 \cong
 \OFilt(\mathcal C^{\mathrm{op}}),
\]
where the second isomorphism is presented as the dual form of Convex HM II.

The third level is the Lawson double-duality consequence of this geometric dual pair.  Substituting the second isomorphism into the first yields
\[
 \mathcal C^{\mathrm{op}}
 \cong
 \OFilt\bigl(\OFilt(\mathcal C^{\mathrm{op}})\bigr).
\]
We call this Convex Hofmann--Mislove III.  The content specific to the convex setting lies in the geometric realization of the first dual by $\KSys(X)$; the resulting double-duality identity itself agrees with the classical Lawson theorem.

We then identify the exact specialization-semilattice condition for the second and third levels.  For $A\in\Id(P)$ and $p\notin A$ we introduce the residual
\[
 R_A(p)=\{x\in P:\exists a\in A,\ p\leq a\vee x\}.
\]
The directed residual compactness property (DRC), requiring these residuals to be compact in the ideal-complement topology, is shown to be equivalent to lower continuity of $\Id(P)$, hence to continuity of $\mathcal C^{\mathrm{op}}$.

Finally we compare DRC with the minimal join-cover refinement property (MCRP).  MCRP implies DRC, but the implication is strict in general.  In distributive $(\vee,0)$-semilattices the gap disappears: DRC, MCRP, strong distributivity, and finite join-prime support are equivalent.  In that setting every residual is principal and the way-below relation of $\mathcal C^{\mathrm{op}}$ admits an explicit finite residual description.
\end{abstract}



\section{Introduction}

The Hofmann--Mislove theorem is one of the fundamental bridges between topology and domain theory.  For a sober topological space, it identifies compact saturated subsets with Scott-open filters of the lattice of open sets; for locally compact sober spaces this correspondence is part of the Lawson self-duality of continuous domains and continuous semilattices.  The classical sources are Hofmann and Mislove~\cite{HofmannMislove1981} and the monographs of Gierz et al.~\cite{Gierz1980,Gierz2003}.  A recent two-sorted reformulation emphasizing the symmetry between open and compact-saturated information is given by Abbadini and Jung~\cite{AbbadiniJung2025}.

Abstract convexity provides a parallel setting in which families of ``convex'' subsets are stable under arbitrary intersections and directed unions.  The general theory was systematically developed by van de Vel~\cite{VandeVel1993}.  In this framework, the convex hull of a singleton determines a specialization preorder, much as the closure of a singleton does in topology.  The order-theoretic importance of this specialization relation becomes particularly strong for sober convex spaces.  Yao and Zhou~\cite{YaoZhou2020} proved that the specialization order of a sober convex space is a join-semilattice and that the entire convex structure is recovered as the ideal lattice of that semilattice.  Their result gives an isomorphism between the category of sober convex spaces and a suitable category of join-semilattices.

The present paper starts from that representation and asks three related questions.

\begin{enumerate}[label=(Q\arabic*)]
\item Is there a Hofmann--Mislove type representation theorem intrinsic to sober convex spaces?
\item Which sober convex spaces admit the geometric second level and the Lawson double-duality third level that, in the topological case, lie behind the stronger forms of the Hofmann--Mislove theory?
\item Can the relevant dual-continuity condition be described directly in the specialization join-semilattice, preferably by join-cover data rather than by abstract domain-theoretic terminology?
\end{enumerate}

The first question has a clean answer.  For a sober convex space $(X,\mathcal C)$ we introduce lower co-compact subsets $K\subseteq X$ and associate to them the family
\[
 \Phi(K)=\{C\in\mathcal C:C\subseteq K\}.
\]
We prove that this yields an order isomorphism
\[
 \LCoc(X)\cong \Hfam(\mathcal C),
\]
where $\Hfam(\mathcal C)$ is the family of nonempty subsets of $\mathcal C$ which are Scott closed in $\mathcal C$ and Scott open in $\mathcal C^{\mathrm{op}}$.  A notable point is that members of $\Hfam(\mathcal C)$ need not be filters.  Hence the theorem is not merely the classical Hofmann--Mislove theorem applied to an auxiliary topology.

For the second question, write
\[
 P=(X,\leq_{\mathcal C}).
\]
By~\cite{YaoZhou2020},
\[
 \mathcal C\cong \Id(P).
\]
The ideal lattice of every join-semilattice is algebraic.  Consequently the extra requirement that $\mathcal C^{\mathrm{op}}$ be continuous is equivalent to $\mathcal C$ being dually algebraic, equivalently bi-algebraic, and also to lower continuity of $\mathcal C$.  This identifies the exact threshold for a second Hofmann--Mislove layer.

At that threshold the compact elements of $\mathcal C^{\mathrm{op}}$ have a direct convex meaning: they are precisely the co-compact convex subsets of $X$.  We denote this compact basis by
\[
 \Kc(X)=\{K\in\mathcal C:K\text{ is co-compact}\}.
\]
Rather than taking $\OFilt(\mathcal C^{\mathrm{op}})$ as an abstract dual domain, we form directly from these geometric objects the domain $\KSys(X)$ of nonempty directed lower systems of members of $\Kc(X)$.  The second convex Hofmann--Mislove theorem then identifies
\[
 {
 \mathcal C^{\mathrm{op}}
 \cong
 \OFilt(\KSys(X)).
 }
\]
Moreover the dual form of the theorem gives
\[
 {
 \KSys(X)
 \cong
 \OFilt(\mathcal C^{\mathrm{op}}).
 }
\]
The two displayed isomorphisms constitute the geometric second Hofmann--Mislove level: $\KSys(X)$ is the first dual written entirely in terms of co-compact convex approximants.  A single co-compact convex set gives a principal system, but in general nonprincipal systems are essential.

The third level is obtained only after replacing this geometric first dual by its Scott-open-filter description.  Combining the two isomorphisms above yields
\[
 {
 \mathcal C^{\mathrm{op}}
 \cong
 \OFilt\bigl(\OFilt(\mathcal C^{\mathrm{op}})\bigr),
 }
\]
which is the standard Lawson double-duality formula.  We record it separately as Convex Hofmann--Mislove III, emphasizing that the double-duality theorem is classical while its preceding geometric realization through $\KSys(X)$ is the specifically convex contribution.

The third question leads to the main order-theoretic construction of the paper.  For a nonempty ideal $A\subseteq P$ and a point $p\notin A$, define
\[
 R_A(p)=\{x\in P:\exists a\in A,\ p\leq a\vee x\}.
\]
Thus $R_A(p)$ consists of those additional elements which, together with an element already available in $A$, suffice to cover $p$.  We place on $P$ the topology generated by complements of ideals and require every such residual to be compact.  This condition is called the \emph{directed residual compactness property} (DRC).  The central characterization theorem states that
\[
 {
 \begin{aligned}
 \DRC
 &\iff \Id(P)\text{ is lower continuous}\\
 &\iff \Id(P)\text{ is dually algebraic}\\
 &\iff \Id(P)^{\mathrm{op}}\text{ is continuous}.
 \end{aligned}}
\]
Hence DRC is not merely a convenient sufficient condition; it is the exact semilattice-side condition for both the geometric HM-II layer and the Lawson HM-III layer.

This characterization clarifies the role of the minimal join-cover refinement property introduced and studied in the lattice literature.  Wehrung~\cite{Wehrung2005} proved that MCRP implies that $\Id(P)$ is bi-algebraic.  Therefore MCRP implies DRC.  We show that this implication is strict by means of an infinite height-two lattice.  The separating example demonstrates an important conceptual distinction: MCRP controls the \emph{number} of minimal join-cover branches, whereas DRC allows infinitely many branches provided that they cannot all disappear along a filtered limiting process.

The distributive pointed case is considerably more rigid.  Using the standard representation of strongly distributive semilattices by finitely generated lower sets~\cite{Ruzicka2003}, together with the characterization of doubly algebraic distributive lattices by lower-set lattices, we obtain
\[
 \DRC
 \iff
 \text{strong distributivity}
 \iff
 \text{finite join-prime support}
 \iff
 \MCRP.
\]
In that setting each residual has a least element, and the way-below relation of $\mathcal C^{\mathrm{op}}$ can be calculated using finitely many join-prime residuals.

The paper is organized as follows.  Section~\ref{sec:background} reviews the classical and convex-space background.  Section~\ref{sec:prelim} collects the order-theoretic preliminaries.  Section~\ref{sec:HMI} proves the first convex Hofmann--Mislove correspondence.  Section~\ref{sec:dual} identifies the dual-continuity threshold, constructs the co-compact convex system domain $\KSys(X)$, proves Convex Hofmann--Mislove II and its dual form, and then isolates the Lawson double-duality consequence as Convex Hofmann--Mislove III.  Section~\ref{sec:DRC} introduces DRC and proves the residual characterization theorem.  Section~\ref{sec:MCRP} compares DRC with MCRP and gives examples.  Section~\ref{sec:distributive} treats distributive $0$-semilattices.  Section~\ref{sec:waybelow} derives explicit residual formulas for the way-below relation.  Section~\ref{sec:stability} records several permanence and non-permanence properties.  The final section summarizes the resulting Hofmann--Mislove hierarchy and lists open directions.

\section{Background and related work}\label{sec:background}

\subsection{The classical Hofmann--Mislove theorem}

For a topological space $X$, let $\mathcal O(X)$ denote its lattice of open sets.  A filter $\mathcal F\subseteq\mathcal O(X)$ is Scott open when it is Scott open in the inclusion order.  The classical Hofmann--Mislove theorem states that for a sober space $X$, Scott-open filters of $\mathcal O(X)$ are represented by compact saturated subsets of $X$ via
\[
 K\longmapsto \{U\in\mathcal O(X):K\subseteq U\}.
\]
See Hofmann--Mislove~\cite{HofmannMislove1981} and Gierz et al.~\cite[Chapter~IV]{Gierz2003}.

The theory has a second, genuinely domain-theoretic layer.  If $L$ is a continuous domain, the poset $\OFilt(L)$ of Scott-open filters, ordered by inclusion, is again a domain, and the canonical map
\[
 x\longmapsto \{F\in\OFilt(L):x\in F\}
\]
recovers $L$ from the double Lawson dual.  In the spatial situation of a locally compact sober space this is the familiar symmetry between open sets and compact saturated sets.  Recent work of Abbadini and Jung~\cite{AbbadiniJung2025} places this symmetry into a broader two-sorted framework.

The present paper does not claim a new Lawson self-duality theorem.  Our aim is instead to identify a geometric convex realization of the first Lawson dual.  In the bi-algebraic convex setting the role of compact-saturated approximants is played by co-compact convex sets, and the corresponding hyperspace is obtained by taking coherent directed lower systems of such sets.  This yields the second convex Hofmann--Mislove level.  The classical Lawson double dual is then separated out as a third level, Convex Hofmann--Mislove III.

\subsection{Abstract convexity and sobriety}

An abstract convex structure on a nonempty set $X$ is a family $\mathcal C\subseteq 2^X$ containing $\emptyset$ and $X$, closed under arbitrary intersections, and closed under directed unions.  This notion belongs to the general theory of convex structures developed in~\cite{VandeVel1993}.

Given $(X,\mathcal C)$, the convex hull of $A\subseteq X$ is
\[
 \co(A)=\bigcap\{C\in\mathcal C:A\subseteq C\}.
\]
The specialization preorder is defined by
\[
 x\leq_{\mathcal C} y
 \quad\Longleftrightarrow\quad
 x\in\co\{y\}.
\]
Following~\cite{YaoZhou2020}, a \emph{polytope} is a convex set of the form $\co(S)$ for a nonempty finite set $S\subseteq X$, and $(X,\mathcal C)$ is \emph{sober} when every polytope is $\co\{x\}$ for a unique $x\in X$.  Sobriety implies the separation condition $\co\{x\}=\co\{y\}\Rightarrow x=y$, so the specialization preorder of a sober convex space is in fact a partial order.

Yao and Zhou~\cite{YaoZhou2020} proved that this specialization order is a join-semilattice.  More importantly, every convex set is exactly an ideal of the specialization semilattice.  Thus sober convex spaces are represented by join-semilattices through ideal completion.

This representation is the basic mechanism behind the present work.  It converts questions about convex sets into questions about algebraic lattices and allows one to transport continuity notions from domain theory back to convex spaces.

\subsection{Ideal lattices, lower continuity, and minimal covers}

For a join-semilattice $P$, the lattice $\Id(P)$ of ideals is always algebraic.  Its compact elements are the principal ideals (together with the adjoined empty ideal under our convention).  The dual behavior of $\Id(P)$ is much subtler.  Wehrung~\cite{Wehrung2005} proved that every algebraic lower-continuous lattice is dually algebraic and, as an application, that if $P$ satisfies the minimal join-cover refinement property, then $\Id(P)$ is bi-algebraic.

MCRP is therefore a strong and useful sufficient condition for the dual continuity required by Lawson theory.  It is, however, not necessary.  One of the purposes of the present paper is to isolate the exact weaker property that is necessary and sufficient.

\subsection{Strongly distributive semilattices}

A distributive $(\vee,0)$-semilattice is called strongly distributive when every element is a finite join of join-irreducible elements.  R\r{u}\v{z}i\v{c}ka~\cite{Ruzicka2003} recalls the standard equivalence between strong distributivity of the compact-element semilattice and representation of the corresponding algebraic lattice as a lattice of lower subsets of a poset.  This will allow us to give a sharp description of DRC in the distributive pointed case.

\section{Preliminaries}\label{sec:prelim}

\subsection{Order-theoretic conventions}

All posets in this paper are ordered by $\leq$.  A subset $D$ of a poset is \emph{directed} if it is nonempty and every two elements of $D$ have a common upper bound in $D$.  Dually, a subset $F$ is \emph{filtered} (or downward directed) if it is nonempty and every two elements of $F$ have a common lower bound in $F$.

A \emph{join-semilattice} is a poset in which every pair $x,y$ has a join $x\vee y$.  No least element is assumed unless it is explicitly mentioned.  If a least element exists, it is denoted by $0$, and the empty join is understood to be $0$.  For a finite nonempty set $E=\{e_1,\ldots,e_n\}$ we write $\bigvee E=e_1\vee\cdots\vee e_n$.

For a poset $P$, a subset $A\subseteq P$ is \emph{lower} if $y\leq x\in A$ implies $y\in A$, and \emph{upper} if $x\in A\leq y$ implies $y\in A$.  We write ${\downarrow}x=\{y:y\leq x\}$ and $\uparrow x=\{y:x\leq y\}$.

\subsection{Convex structures and specialization}

\begin{definition}
A \emph{convex structure} on a nonempty set $X$ is a family $\mathcal C\subseteq 2^X$ such that
\begin{enumerate}[label=(C\arabic*)]
\item $\emptyset,X\in\mathcal C$;
\item $\bigcap_{i\in I} C_i\in\mathcal C$ for every family $\{C_i:i\in I\}\subseteq\mathcal C$;
\item $\bigcup_{j\in J}D_j\in\mathcal C$ whenever $\{D_j:j\in J\}$ is directed subset of $\mathcal{C}$.
\end{enumerate}
The pair $(X,\mathcal C)$ is called a \emph{convex space}.
\end{definition}

For $A\subseteq X$ define
\[
 \co(A)=\bigcap\{C\in\mathcal C:A\subseteq C\}.
\]
The specialization preorder is
\[
 x\leq_{\mathcal C}y
 \quad\Longleftrightarrow\quad
 x\in\co\{y\}.
\]
For every $x\in X$ one has $\co\{x\}={\downarrow}x$ with respect to this preorder.

\begin{definition}[Polytope and sobriety]\label{def:sober}
A subset $F\subseteq X$ is a \emph{polytope} if
\[
 F=\co(S)
\]
for some nonempty finite set $S\subseteq X$.  The convex space $(X,\mathcal C)$ is \emph{sober} if for every polytope $F$ there exists a unique point $x\in X$ such that
\[
 F=\co\{x\}.
\]
It is called $S_0$ if $\co\{x\}=\co\{y\}$ implies $x=y$.  Every sober convex space is $S_0$, and hence its specialization preorder is antisymmetric.
\end{definition}

\begin{example}[The ideal convexity]\label{ex:ideal-convexity}
Let $P$ be a join-semilattice and let $\Id(P)$ consist of the empty set and all lower subsets of $P$ closed under nonempty finite joins.  Then $(P,\Id(P))$ is a convex space: arbitrary intersections of ideals are ideals, and directed unions of ideals are ideals.  Moreover, if $S\subseteq P$ is nonempty and finite, then
\[
 \co(S)=\downarrow\!\bigl(\bigvee S\bigr).
\]
Consequently $(P,\Id(P))$ is sober.  This construction supplies the basic class of examples used throughout the paper.
\end{example}

We use the following representation theorem of Yao and Zhou~\cite{YaoZhou2020}.

\begin{theorem}[Sober convex representation]\label{thm:YZ}
Let $(X,\mathcal C)$ be a sober convex space.  Then $P=(X,\leq_{\mathcal C})$ is a join-semilattice and
\[
 {\mathcal C=\Id(P).}
\]
In particular,
\[
 \co\{x\}={\downarrow}x,
 \qquad
 \co\{x,y\}=\downarrow(x\vee y).
\]
\end{theorem}

Throughout the paper, unless explicitly stated otherwise, $\Id(P)$ contains the empty ideal.  When it is useful to distinguish the conventional nonempty ideal lattice, we write $\Idp(P)$.

\subsection{Ideal lattices}

An ideal $I\subseteq P$ is a lower subset closed under nonempty finite joins.  Under inclusion, $\Id(P)$ is a complete lattice.  Meets are intersections, and joins are ideal-generated unions.

\begin{proposition}\label{prop:Id-algebraic}
For every join-semilattice $P$, the complete lattice $\Id(P)$ is algebraic.  Its compact elements are
\[
 \K(\Id(P))=\{\emptyset\}\cup\{{\downarrow}p:p\in P\}.
\]
\end{proposition}

\begin{proof}
For every ideal $I$,
\[
 I=\bigcup_{p\in I}{\downarrow}p
  =\bigvee_{p\in I}{\downarrow}p.
\]
Moreover $\{{\downarrow}p:p\in I\}$ is directed because
\[
 {\downarrow}p,{\downarrow}q\subseteq\downarrow(p\vee q).
\]
Each principal ideal is compact: if ${\downarrow}p\subseteq\bigvee D$ for a directed family $D\subseteq\Id(P)$, then $p$ belongs to the union of $D$, so $p\in I$ for some $I\in D$, whence ${\downarrow}p\subseteq I$.  The empty ideal is compact as the least element.

Conversely, let $I\neq\emptyset$ be compact.  Since
\[
 I=\bigvee_{p\in I}{\downarrow}p
\]
and the family on the right is directed, compactness yields $p\in I$ such that $I\subseteq{\downarrow}p$.  Since $I$ is lower and $p\in I$, also ${\downarrow}p\subseteq I$.  Hence $I={\downarrow}p$.  Thus the list in the statement contains all compact elements.
\end{proof}

\subsection{Scott topology and continuity}

Let $L$ be a dcpo.  A subset $U\subseteq L$ is Scott open if it is upper and inaccessible by directed suprema.  A subset $F\subseteq L$ is Scott closed if it is lower and closed under directed suprema.  We write $\SO(L)$ and $\SC(L)$ for the families of Scott-open and Scott-closed subsets.

The way-below relation is
\[
 x\ll y
\]
if, whenever $D\subseteq L$ is directed and $y\leq\bigvee D$, one has $x\leq d$ for some $d\in D$.  A dcpo is continuous if
\[
 y=\bigvee\{x:x\ll y\}.
\]
A compact element is an element $k$ satisfying $k\ll k$.  A dcpo is algebraic if every element is a directed supremum of compact elements below it.

If $L$ is a meet-semilattice, a \emph{filter} of $L$ means a nonempty upper subset closed under binary meets.  If, in addition, $L$ is a dcpo, a \emph{Scott-open filter} is a filter which is Scott open.  We denote the poset of Scott-open filters of $L$, ordered by inclusion, by $\OFilt(L)$.  This convention applies both to complete lattices and, later, to the algebraic meet-semilattice $\KSys(X)$.

A complete lattice $L$ is \emph{lower continuous} if
\[
 a\vee\bigwedge D
 =
 \bigwedge_{d\in D}(a\vee d)
\tag{LC}
\]
for every nonempty downward directed subset $D\subseteq L$.

We shall use the following standard implication; see Wehrung~\cite[Lemma~6.2]{Wehrung2005}.

\begin{theorem}\label{thm:alg-lc-dualalg}
Every algebraic lower-continuous lattice is dually algebraic.
\end{theorem}

The converse implication needed below is immediate: if $L$ is dually algebraic, then $L^{\mathrm{op}}$ is algebraic, hence continuous and in particular meet-continuous; translated back to $L$, this is lower continuity.

\section{The first convex Hofmann--Mislove Theorem}\label{sec:HMI}

We now formulate the convex analogue of the first Hofmann--Mislove correspondence.

\begin{definition}
Let $(X,\mathcal C)$ be a convex space.  A subset $K\subseteq X$ is \emph{lower} if
\[
 y\leq_{\mathcal C}x\in K\Longrightarrow y\in K.
\]
It is \emph{co-compact with respect to $\mathcal C$} if, for every filtered family $\mathcal D\subseteq\mathcal C$,
\[
 \bigcap\mathcal D\subseteq K
\quad\Longrightarrow\quad
 \exists D\in\mathcal D\text{ with }D\subseteq K.
\]
We write $\LCoc(X)$ for the lower co-compact subsets of $X$.
\end{definition}

The co-compact members which are themselves convex will play a special role in the second Hofmann--Mislove correspondence.  We write
\[
 \Kc(X)=\LCoc(X)\cap\mathcal C
 =\{K\in\mathcal C:K\text{ is co-compact}\}.
\]
We call the members of $\Kc(X)$ \emph{co-compact convex objects}.

Equivalently, $K$ is co-compact if every family $(C_i)_{i\in I}\subseteq\mathcal C$ satisfying
$\bigcap_{i\in I}C_i\subseteq K$ has a finite subfamily whose intersection is contained in $K$.  Indeed, finite intersections of the $C_i$ form a filtered family.

Define
\[
 \Hfam(\mathcal C)
 =\SC(\mathcal C)\cap \SO(\mathcal C^{\mathrm{op}})\backslash\{\emptyset\}
\]
For $K\subseteq X$ and $\mathfrak F\subseteq\mathcal C$, set
\[
 \Phi(K)=\{C\in\mathcal C:C\subseteq K\},
 \qquad
 \Psi(\mathfrak F)=\bigcup\mathfrak F.
\]

\begin{theorem}[Convex Hofmann--Mislove I]\label{thm:HMI}
Let $(X,\mathcal C)$ be a sober convex space.  Then
\[
 \Phi:\LCoc(X)\longrightarrow\Hfam(\mathcal C)
\]
is an order isomorphism with inverse $\Psi$.
\end{theorem}

\begin{proof}
Let $P=(X,\leq_{\mathcal C})$ be the specialization join-semilattice of $(X,\mathcal C)$.  Since the space is sober, by Theorem \ref{thm:YZ}, we have $\mathcal C=\Id(P)$. In particular, every convex set is a lower subset of $P$ closed under finite joins, and $\co\{x\}={\downarrow}x\ (\forall x\in X)$. We prove the theorem in three steps.

\textbf{Step 1. $\Phi$ is well defined, that is, if $K\in\LCoc(X)$, then $\Phi(K)\in \Hfam(\mathcal C)$.}

First, $\Phi(K)$ is nonempty because $\emptyset\in\mathcal C$ and $\emptyset\subseteq K$. If $C\in\Phi(K)$ and $D\in\mathcal C$ satisfies $D\subseteq C$, then $D\subseteq C\subseteq K$ and then $D\in\Phi(K)$. Thus $\Phi(K)$ is lower in $(\mathcal C,\subseteq)$.  Let $\mathcal D\subseteq\Phi(K)$ be directed with respect to inclusion.  Since $\mathcal C$ is closed under directed unions, $\bigcup\mathcal D\in\mathcal C$. Every member of $\mathcal D$ is contained in $K$, we have $\bigcup\mathcal D\subseteq K$. Therefore $\bigcup\mathcal D\in\Phi(K)$. Hence $\Phi(K)$ is Scott closed in $\mathcal C$.

Second, let $\mathcal D\subseteq\mathcal C$ be a nonempty filtered family and suppose $\bigcap\mathcal D\in\Phi(K)$. Then $\bigcap\mathcal D\subseteq K$. Since $K$ is co-compact, there exists $D\in\mathcal D$ with $D\subseteq K$, i.e.
$ D\in\Phi(K)$. A filtered family in $\mathcal C$ is a directed family in $\mathcal C^{\mathrm{op}}$, so this is exactly the inaccessibility condition for Scott openness.  Hence $\Phi(K)\in\Hfam(\mathcal C)$.

In a summary, $\Phi$ is well defined.

\textbf{Step 2. $\Psi$ is well defined, that is, if $\mathfrak F\in\Hfam(\mathcal C)$, then $K=\Psi(\mathfrak F)=\bigcup\mathfrak F\in \LCoc(X)$.}

First, every $F\in\mathfrak F$ is a lower subset of $P$. Therefore their union $K$ is lower.

We now prove the following auxiliary fact, which will also be used in Step~3:
\[
 C\in\mathcal C,\quad C\subseteq K
 \quad\Longrightarrow\quad
 C\in\mathfrak F.
\tag{3.1}\label{eq:HMI-aux}
\]
If $C=\emptyset$, then $C\in\mathfrak{F}$ since $\mathfrak{F}$ is nonempty and lower. Now assume $C\neq\emptyset$.  For each $x\in C$, if $x\in C\subseteq K=\bigcup\mathfrak F$, then there exists $F_x\in\mathfrak F$ such $x\in F_x$.  Since $F_x$ is lower in $P$, we have ${\downarrow}x=\co\{x\}\subseteq F_x$.
Because $\mathfrak F$ is lower in $\mathcal C$, it follows that ${\downarrow}x\in\mathfrak F
 \ (\forall x\in C)$. The family $\{{\downarrow}x:x\in C\}$ is directed and $C=\bigcup_{x\in C}{\downarrow}x$.
Since $\mathfrak{F}$ is Scott closed, we have $C\in\mathfrak F$.

It remains to show that $K$ is co-compact.  Let $\mathcal D\subseteq\mathcal C$ be a nonempty filtered family and assume
$\bigcap\mathcal D\subseteq K$. Since $\mathcal C$ is closed under arbitrary intersections,
$\bigcap\mathcal D\in\mathcal C$.
By \eqref{eq:HMI-aux},
$\bigcap\mathcal D\in\mathfrak F$.
Viewed in $\mathcal C^{\mathrm{op}}$, the family $\mathcal D$ is directed and has supremum
$\bigvee_{\mathcal C^{\mathrm{op}}}\mathcal D=\bigcap\mathcal D$.
Since $\mathfrak F$ is Scott open in $\mathcal C^{\mathrm{op}}$, there exists $D\in\mathcal D$ with $D\in\mathfrak F$.  By the definition of $K$,
$D\subseteq\bigcup\mathfrak F=K$.
Hence $K$ is co-compact.  We have shown that
$\Psi(\mathfrak F)\in\LCoc(X)$.

\textbf{Step 3. $\Phi$ and $\Psi$ are mutually inverse.}

Let $K\in\LCoc(X)$.  By definition,
\[
 \Psi\Phi(K)
 =
 \bigcup\{C\in\mathcal C:C\subseteq K\}
 \subseteq K.
\]
Conversely, if $x\in K$, lowerness of $K$ gives
${\downarrow}x\subseteq K$.
Since ${\downarrow}x=\co\{x\}\in\mathcal C$, we have ${\downarrow}x\in\Phi(K)$, whence
$ x\in{\downarrow}x\subseteq\Psi\Phi(K)$.
Thus
$\Psi\Phi(K)=K$.

Now let $\mathfrak F\in\Hfam(\mathcal C)$.  The inclusion
\[
 \mathfrak F\subseteq\Phi\Psi(\mathfrak F)
\]
is immediate because every $F\in\mathfrak F$ is contained in $\bigcup\mathfrak F$.  Conversely, if
$
 C\in\Phi\Psi(\mathfrak F)$,
then $C\in\mathcal C$ and
$
 C\subseteq\bigcup\mathfrak F$.
By \eqref{eq:HMI-aux}, $C\in\mathfrak F$.  Hence
\[
 \Phi\Psi(\mathfrak F)=\mathfrak F.
\]

Finally, both maps are clearly order preserving. Therefore $\Phi$ and $\Psi$ are mutually inverse order isomorphisms.
\end{proof}

\begin{remark}\label{rem:not-filter}
The family $\mathfrak F\in\Hfam(\mathcal C)$ need not be a filter.  This is the basic structural difference between \cref{thm:HMI} and the classical topological Hofmann--Mislove theorem.
\end{remark}

\begin{example}[A finite Boolean example]\label{ex:boolean4}
Let
\[
 P=\{0,a,b,1\},\qquad a\vee b=1,
\]
be the four-element Boolean lattice.  With the empty ideal allowed,
\[
 \Id(P)=\{\emptyset,\{0\},\{0,a\},\{0,b\},P\}.
\]
Since the poset is finite, Scott closed subsets are precisely lower subsets, and Scott-open subsets of the opposite order are again lower subsets of $\Id(P)$.

Hence
\[
 \mathfrak F=
 \{\emptyset,\{0\},\{0,a\},\{0,b\}\}
\]
belongs to $\Hfam(\Id(P))$.  But
\[
 \{0,a\}\vee\{0,b\}=P\notin\mathfrak F,
\]
so $\mathfrak F$ is not a filter of $\Id(P)^{\mathrm{op}}$.  Its represented subset is
\[
 \Psi(\mathfrak F)=\{0,a,b\},
\]
which is lower and co-compact but is not convex because it is not closed under $a\vee b=1$.
\end{example}

The preceding example also clarifies exactly where the present correspondence meets the classical filter-based Hofmann--Mislove picture.

\begin{proposition}[The filter interface]\label{prop:filter-interface}
Let $(X,\mathcal C)$ be sober and let $\mathfrak F\in\Hfam(\mathcal C)$.  Then $\mathfrak F$ is a filter of $\mathcal C^{\mathrm{op}}$ if and only if there exists $K\in\Kc(X)$ such that
\[
 \mathfrak F=\downarrow_{\mathcal C}K
 =\{C\in\mathcal C:C\subseteq K\}.
\]
Equivalently,
\[
 \Hfam(\mathcal C)\cap\OFilt(\mathcal C^{\mathrm{op}})
 =\{\downarrow_{\mathcal C}K:K\in\Kc(X)\}.
\]
\end{proposition}

\begin{proof}
Suppose first that $\mathfrak F$ is a filter of $\mathcal C^{\mathrm{op}}$.  Since a filter is closed under finite meets in $\mathcal C^{\mathrm{op}}$, the family $\mathfrak F$ is directed in $(\mathcal C,\subseteq)$.  Scott closedness therefore gives
\[
 K:=\bigvee_{\mathcal C}\mathfrak F=\bigcup\mathfrak F\in\mathfrak F.
\]
Because $\mathfrak F$ is lower in $\mathcal C$, it follows that $\mathfrak F=\downarrow_{\mathcal C}K$.  Scott openness in $\mathcal C^{\mathrm{op}}$ says exactly that $K$ is compact in $\mathcal C^{\mathrm{op}}$, i.e. that $K$ is a co-compact convex set.

Conversely, if $K\in\mathcal C$ is co-compact, then $\downarrow_{\mathcal C}K$ is Scott closed in $\mathcal C$ and Scott open in $\mathcal C^{\mathrm{op}}$.  It is a filter of $\mathcal C^{\mathrm{op}}$ because it is lower in $\mathcal C$ and, whenever $C,D\subseteq K$ are convex,
\[
 C\vee_{\mathcal C}D=\co(C\cup D)\subseteq K.
\]
\end{proof}

\begin{remark}
Thus the classical Lawson-filter objects form a distinguished principal part of the larger family $\Hfam(\mathcal C)$.  The first convex Hofmann--Mislove correspondence is genuinely broader because its represented lower co-compact subsets need not be convex.
\end{remark}

\section{Dual continuity and the higher convex Hofmann--Mislove levels}\label{sec:dual}

The preceding theorem needs only sobriety.  To recover the Lawson-duality part of the Hofmann--Mislove picture, one needs continuity of the opposite convex-set lattice.

\begin{proposition}\label{prop:dual-equivalences}
Let $(X,\mathcal C)$ be a sober convex space.  The following are equivalent:
\begin{enumerate}[label=$(\arabic*)$]
\item $\mathcal C^{\mathrm{op}}$ is a continuous lattice;
\item $\mathcal C$ is lower continuous;
\item $\mathcal C$ is dually algebraic;
\item $\mathcal C$ is bi-algebraic.
\end{enumerate}
\end{proposition}

\begin{proof}
Put
\[
 P=(X,\leq_{\mathcal C}).
\]
Since $(X,\mathcal C)$ is sober, \cref{thm:YZ} gives
\[
 \mathcal C\cong \Id(P).
\]
By \cref{prop:Id-algebraic}, $\Id(P)$ is an algebraic complete lattice.  Hence, throughout the proof, we may regard $\mathcal C$ itself as an algebraic complete lattice.  We prove the implications in detail.

\medskip
\noindent\emph{(i)$\Rightarrow$(ii).}
Assume that $\mathcal C^{\mathrm{op}}$ is a continuous lattice.  Every continuous lattice is meet-continuous: if $L$ is continuous, $a\in L$, and $D\subseteq L$ is directed and nonempty, then
\[
 a\wedge\bigvee D
 =
 \bigvee_{d\in D}(a\wedge d).
\tag{5.1a}\label{eq:meet-continuity-thm51}
\]
We apply this identity to the lattice
\[
 L=\mathcal C^{\mathrm{op}}.
\]
Let $A\in\mathcal C$, and let $\mathcal D\subseteq\mathcal C$ be a nonempty downward directed family with respect to inclusion.  Since the order is reversed in $\mathcal C^{\mathrm{op}}$, the family $\mathcal D$ is directed in $L$.  Moreover,
\[
 \bigvee_{L}\mathcal D
 =
 \bigcap_{D\in\mathcal D}D,
\]
while meet in $L$ is join in $\mathcal C$.  Therefore the left-hand side of \eqref{eq:meet-continuity-thm51} becomes
\[
 A\wedge_L\bigvee_L\mathcal D
 =
 A\vee_{\mathcal C}\bigcap_{D\in\mathcal D}D.
\]
Similarly,
\[
 \bigvee_L\{A\wedge_L D:D\in\mathcal D\}
 =
 \bigcap_{D\in\mathcal D}(A\vee_{\mathcal C}D).
\]
Hence meet-continuity of $\mathcal C^{\mathrm{op}}$ gives
\[
 A\vee_{\mathcal C}\bigcap_{D\in\mathcal D}D
 =
 \bigcap_{D\in\mathcal D}(A\vee_{\mathcal C}D),
\]
which is precisely lower continuity of $\mathcal C$.

\medskip
\noindent\emph{(ii)$\Rightarrow$(iii).}
Assume that $\mathcal C$ is lower continuous.  Since $\mathcal C$ is already algebraic, it is enough to prove that every element of $\mathcal C$ is an infimum of dually compact elements lying above it.  We give the standard argument (cf.\ \cite[Lemma~6.2]{Wehrung2005}) in full.

For clarity, let $L$ denote an arbitrary algebraic lower-continuous lattice; at the end we apply the argument to $L=\mathcal C$.  Recall that an element $m\in L$ is \emph{dually compact} if it is compact in $L^{\mathrm{op}}$, equivalently, whenever $D\subseteq L$ is nonempty and downward directed and
\[
 \bigwedge D\leq m,
\]
there exists $d\in D$ such that
\[
 d\leq m.
\tag{5.1b}\label{eq:dualcompact-thm51}
\]

Fix $x\in L$.  We show that for every $y\in L$ with $y\nleq x$ there exists a dually compact element $m$ such that
\[
 x\leq m
 \qquad\text{and}\qquad
 y\nleq m.
\tag{5.1c}\label{eq:separate-thm51}
\]
Because $L$ is algebraic,
\[
 y=\bigvee\{k\in K(L):k\leq y\}.
\]
If every compact $k\leq y$ satisfied $k\leq x$, then we would have $y\leq x$, contrary to the choice of $y$.  Hence there exists a compact element $k\in K(L)$ such that
\[
 k\leq y
 \qquad\text{and}\qquad
 k\nleq x.
\tag{5.1d}\label{eq:k-choice-thm51}
\]
Consider
\[
 \mathcal S
 =
 \{z\in L:x\leq z\text{ and }k\nleq z\},
\]
ordered by the order of $L$.  The set $\mathcal S$ is nonempty because $x\in\mathcal S$.

We verify the hypothesis of Zorn's lemma.  Let $\mathcal T\subseteq\mathcal S$ be a chain and put
\[
 t=\bigvee\mathcal T.
\]
Clearly $x\leq t$.  We claim that $k\nleq t$.  Indeed, a nonempty chain is directed, and compactness of $k$ would imply, from $k\leq\bigvee\mathcal T$, that $k\leq z$ for some $z\in\mathcal T$, contradicting $z\in\mathcal S$.  (For the empty chain, $x$ itself is an upper bound in $\mathcal S$.)  Thus $t\in\mathcal S$.  By Zorn's lemma, $\mathcal S$ has a maximal element; denote it by $m$.

We now prove that $m$ is dually compact.  Let $D\subseteq L$ be nonempty and downward directed, and suppose that
\[
 \bigwedge D\leq m.
\tag{5.1e}\label{eq:meet-below-m-thm51}
\]
Assume, toward a contradiction, that no member of $D$ lies below $m$.  Thus
\[
 d\nleq m
 \qquad(d\in D).
\]
Consequently $m\vee d>m$ for every $d\in D$.  Since $x\leq m\leq m\vee d$ and $m$ is maximal in $\mathcal S$, the element $m\vee d$ cannot belong to $\mathcal S$.  Therefore
\[
 k\leq m\vee d
 \qquad(d\in D).
\tag{5.1f}\label{eq:k-below-md-thm51}
\]
Taking meets and using lower continuity of $L$, we obtain
\[
 k
 \leq
 \bigwedge_{d\in D}(m\vee d)
 =
 m\vee\bigwedge D
 \leq
 m,
\]
where the last inequality follows from \eqref{eq:meet-below-m-thm51}.  This contradicts $m\in\mathcal S$, which says $k\nleq m$.  Hence some $d\in D$ satisfies $d\leq m$, proving \eqref{eq:dualcompact-thm51}.  Thus $m$ is dually compact.

Finally, since $k\leq y$ and $k\nleq m$, we necessarily have $y\nleq m$; otherwise $k\leq y\leq m$.  Hence \eqref{eq:separate-thm51} is proved.

Let
\[
 K^{\partial}_x
 =
 \{m\in L:m\text{ is dually compact and }x\leq m\}.
\]
We claim that
\[
 x=\bigwedge K^{\partial}_x.
\tag{5.1g}\label{eq:dual-algebraic-representation-thm51}
\]
The inequality $x\leq\bigwedge K^{\partial}_x$ is immediate.  If the reverse inequality failed, then
\[
 y:=\bigwedge K^{\partial}_x\nleq x.
\]
Applying the separation statement \eqref{eq:separate-thm51} to this $y$ yields a dually compact $m\geq x$ such that $y\nleq m$.  But $m\in K^{\partial}_x$, and hence by definition of $y$ we have $y\leq m$, a contradiction.  Therefore \eqref{eq:dual-algebraic-representation-thm51} holds.

Thus every element of $L$ is an infimum of dually compact elements above it, i.e.\ $L$ is dually algebraic.  Applying this to $L=\mathcal C$ proves (iii).

\medskip
\noindent\emph{(iii)$\Rightarrow$(i).}
Assume that $\mathcal C$ is dually algebraic.  By definition, this means that $\mathcal C^{\mathrm{op}}$ is algebraic.  Every algebraic dcpo is continuous: if $y$ is the directed supremum of the compact elements below it, then each such compact element is way below $y$, and consequently
\[
 y=\bigvee\{x:x\ll y\}.
\]
Since $\mathcal C^{\mathrm{op}}$ is already a complete lattice, it is therefore a continuous lattice.  Hence (i) holds.

\medskip
\noindent\emph{(iii)$\Longleftrightarrow$(iv).}
By \cref{thm:YZ,prop:Id-algebraic}, $\mathcal C$ is algebraic independently of any of the conditions above.  Thus saying that $\mathcal C$ is dually algebraic is equivalent to saying that it is both algebraic and dually algebraic, namely, bi-algebraic.

Combining the preceding implications gives
\[
 \textup{(i)}\Longrightarrow\textup{(ii)}\Longrightarrow\textup{(iii)}
 \Longrightarrow\textup{(i)},
\]
together with \textup{(iii)}$\Longleftrightarrow$\textup{(iv)}.  Hence all four conditions are equivalent.
\end{proof}

Because meet in $\mathcal C$ is intersection and join is convex hull of union, lower continuity has an intrinsic convex form.

\begin{corollary}[Convex lower-continuity law]\label{cor:convexLC}
For a sober convex space $(X,\mathcal C)$, the conditions of \cref{prop:dual-equivalences} are equivalent to
\[
 {
 \co\!\left(A\cup\bigcap\mathcal D\right)
 =
 \bigcap_{D\in\mathcal D}\co(A\cup D)
 }
\tag{4.1}\label{eq:convex-LC}
\]
for every $A\in\mathcal C$ and every nonempty filtered family $\mathcal D\subseteq\mathcal C$.
\end{corollary}

\begin{definition}
A sober convex space satisfying the equivalent conditions of \cref{prop:dual-equivalences} is called \emph{bi-algebraic}.
\end{definition}

\subsection{The co-compact convex basis}

We first identify the geometric compact basis of the dual convex-set lattice.

\begin{lemma}[Finite-intersection stability]\label{lem:Kc-intersection}
For every sober convex space $(X,\mathcal C)$,
\[
 X\in\Kc(X),
\]
and if $K,H\in\Kc(X)$, then
\[
 K\cap H\in\Kc(X).
\]
Consequently $\Kc(X)$ is closed under all nonempty finite intersections.
\end{lemma}

\begin{proof}
The set $X$ is convex.  It is co-compact because, for every nonempty filtered family $\mathcal D\subseteq\mathcal C$, any chosen $D\in\mathcal D$ satisfies $D\subseteq X$.

Now let $K,H\in\Kc(X)$ and let $\mathcal D\subseteq\mathcal C$ be a nonempty filtered family satisfying
\[
 \bigcap\mathcal D\subseteq K\cap H.
\]
Then
\[
 \bigcap\mathcal D\subseteq K
 \qquad\text{and}\qquad
 \bigcap\mathcal D\subseteq H.
\]
Since $K$ and $H$ are co-compact, there exist $D_K,D_H\in\mathcal D$ such that
\[
 D_K\subseteq K,
 \qquad
 D_H\subseteq H.
\]
Filteredness of $\mathcal D$ gives $D\in\mathcal D$ with
\[
 D\subseteq D_K\cap D_H.
\]
Therefore
\[
 D\subseteq K\cap H.
\]
Thus $K\cap H$ is co-compact.  It is convex because $\mathcal C$ is closed under arbitrary intersections.  Hence $K\cap H\in\Kc(X)$.
\end{proof}

\begin{proposition}[Co-compact convex basis]\label{prop:Kc-basis}
Let $(X,\mathcal C)$ be a bi-algebraic sober convex space.  Then
\[
 {
 \K(\mathcal C^{\mathrm{op}})=\Kc(X).
 }
\tag{4.2}\label{eq:Kc-compact-basis}
\]
Moreover, for every $A\in\mathcal C$,
\[
 {
 A
 =
 \bigcap\{K\in\Kc(X):A\subseteq K\}.
 }
\tag{4.3}\label{eq:Kc-reconstruction}
\]
The family
\[
 \mathcal B_A
 =
 \{K\in\Kc(X):A\subseteq K\}
\]
is nonempty and filtered with respect to inclusion.
\end{proposition}

\begin{proof}
Put
\[
 L=\mathcal C^{\mathrm{op}}.
\]
Because $(X,\mathcal C)$ is bi-algebraic, $L$ is algebraic.

We first prove \eqref{eq:Kc-compact-basis}.  Let $K\in\mathcal C$.  By definition, $K$ is compact in $L$ if, for every directed family $\mathcal D\subseteq L$,
\[
 K\leq_L\bigvee_L\mathcal D
 \quad\Longrightarrow\quad
 \exists D\in\mathcal D\text{ with }K\leq_L D.
\]
A directed family in $L=\mathcal C^{\mathrm{op}}$ is exactly a filtered family in $\mathcal C$, and
\[
 \bigvee_L\mathcal D
 =
 \bigcap\mathcal D.
\]
Furthermore,
\[
 K\leq_L\bigcap\mathcal D
 \iff
 \bigcap\mathcal D\subseteq K,
\]
and
\[
 K\leq_L D
 \iff
 D\subseteq K.
\]
Thus compactness of $K$ in $L$ is precisely co-compactness of the convex set $K$.  Hence
\[
 \K(L)=\Kc(X).
\]

Since $L$ is algebraic, every $A\in L$ is the directed supremum of the compact elements below it:
\[
 A
 =
 \bigvee_L\{K\in\K(L):K\leq_L A\}.
\]
Translating the order back to inclusion gives
\[
 K\leq_L A
 \iff
 A\subseteq K,
\]
while the supremum in $L$ is intersection in $\mathcal C$.  Therefore
\[
 A
 =
 \bigcap\{K\in\Kc(X):A\subseteq K\},
\]
which is \eqref{eq:Kc-reconstruction}.

The compact elements below $A$ form a directed family in $L$.  Under the opposite order, this says exactly that $\mathcal B_A$ is filtered by inclusion.  It is nonempty because $X\in\Kc(X)$ and $A\subseteq X$.
\end{proof}

\subsection{The co-compact convex system domain}

The compact basis $\Kc(X)$ is generally not itself the whole Lawson dual object.  The appropriate geometric completion consists of coherent systems of co-compact convex approximants.

\begin{definition}[Co-compact convex systems]\label{def:KSys}
Let $(X,\mathcal C)$ be a bi-algebraic sober convex space.  Define
\[
 {
 \KSys(X)
 =
 \left\{
 \mathcal I\subseteq\Kc(X):
 \begin{array}{l}
 \mathcal I\neq\emptyset,\\
 \mathcal I\text{ is lower in }(\Kc(X),\subseteq),\\
 \mathcal I\text{ is directed in }(\Kc(X),\subseteq)
 \end{array}
 \right\}.
 }
\tag{4.4}\label{eq:KSys-def}
\]
The members of $\KSys(X)$ are called \emph{co-compact convex systems}, or simply \emph{$K$-systems}.  The order on $\KSys(X)$ is inclusion.

For $K\in\Kc(X)$ we write
\[
 {
 \Kdown{K}
 =
 \{H\in\Kc(X):H\subseteq K\}
 }
\tag{4.5}\label{eq:principal-KSys}
\]
for the principal $K$-system generated by $K$.
\end{definition}

\begin{proposition}[The $K$-system domain]\label{prop:KSys-domain}
Let $(X,\mathcal C)$ be a bi-algebraic sober convex space.  Then $(\KSys(X),\subseteq)$ is an algebraic dcpo and a meet-semilattice.  More precisely:
\begin{enumerate}[label=\textup{(\roman*)}]
\item if $\{\mathcal I_\lambda\}_{\lambda\in\Lambda}$ is directed in $\KSys(X)$, then
\[
 \bigvee_{\lambda\in\Lambda}\mathcal I_\lambda
 =
 \bigcup_{\lambda\in\Lambda}\mathcal I_\lambda;
\]
\item for $\mathcal I,\mathcal J\in\KSys(X)$,
\[
 \mathcal I\wedge\mathcal J
 =
 \mathcal I\cap\mathcal J;
\]
\item the compact elements are exactly the principal systems:
\[
 {
 \K(\KSys(X))
 =
 \{\Kdown{K}:K\in\Kc(X)\}.
 }
\tag{4.6}\label{eq:KSys-compacts}
\]
\end{enumerate}
\end{proposition}

\begin{proof}
We verify the three assertions carefully.

\smallskip
\noindent\emph{Directed suprema.}
Let $\{\mathcal I_\lambda\}_{\lambda\in\Lambda}$ be directed with respect to inclusion and set
\[
 \mathcal I=\bigcup_{\lambda\in\Lambda}\mathcal I_\lambda.
\]
The union is nonempty.  It is lower because each $\mathcal I_\lambda$ is lower.  To prove directedness, take $K,H\in\mathcal I$.  Choose $\lambda,\mu$ with
\[
 K\in\mathcal I_\lambda,
 \qquad
 H\in\mathcal I_\mu.
\]
Directedness of the family of systems gives $\nu$ such that
\[
 \mathcal I_\lambda\cup\mathcal I_\mu
 \subseteq
 \mathcal I_\nu.
\]
Since $\mathcal I_\nu$ is directed, there exists $M\in\mathcal I_\nu\subseteq\mathcal I$ with
\[
 K\cup H\subseteq M.
\]
Hence $\mathcal I\in\KSys(X)$.  It is plainly the least upper bound of the family.

\smallskip
\noindent\emph{Binary meets.}
Let $\mathcal I,\mathcal J\in\KSys(X)$.  We first show that $\mathcal I\cap\mathcal J$ is nonempty.  Choose
\[
 K\in\mathcal I,
 \qquad
 H\in\mathcal J.
\]
By \cref{lem:Kc-intersection}, $K\cap H\in\Kc(X)$.  Since
\[
 K\cap H\subseteq K
 \qquad\text{and}\qquad
 K\cap H\subseteq H,
\]
lowerness gives
\[
 K\cap H\in\mathcal I\cap\mathcal J.
\]
The intersection is obviously lower.

To prove directedness, let $A,B\in\mathcal I\cap\mathcal J$.  Since $\mathcal I$ is directed, there exists $K\in\mathcal I$ such that
\[
 A\cup B\subseteq K.
\]
Similarly there exists $H\in\mathcal J$ such that
\[
 A\cup B\subseteq H.
\]
Again $K\cap H\in\Kc(X)$.  Moreover
\[
 A\cup B\subseteq K\cap H,
\]
and, because $K\cap H\subseteq K,H$, lowerness gives
\[
 K\cap H\in\mathcal I\cap\mathcal J.
\]
Thus $\mathcal I\cap\mathcal J$ is directed.  Hence it is a $K$-system, and it is clearly the greatest lower bound of $\mathcal I$ and $\mathcal J$.

\smallskip
\noindent\emph{Compact elements.}
Fix $K\in\Kc(X)$.  Suppose that $\{\mathcal I_\lambda\}$ is directed in $\KSys(X)$ and
\[
 \Kdown{K}
 \subseteq
 \bigcup_\lambda\mathcal I_\lambda.
\]
Since $K\in\Kdown{K}$, there exists $\lambda_0$ with $K\in\mathcal I_{\lambda_0}$.  Lowerness of $\mathcal I_{\lambda_0}$ then yields
\[
 \Kdown{K}\subseteq\mathcal I_{\lambda_0}.
\]
Therefore $\Kdown{K}$ is compact.

Conversely, let $\mathcal I\in\KSys(X)$.  Since $\mathcal I$ is lower,
\[
 \mathcal I
 =
 \bigcup_{K\in\mathcal I}\Kdown{K}.
\tag{4.7}\label{eq:KSys-principal-union}
\]
The family $\{\Kdown{K}:K\in\mathcal I\}$ is directed: if $K,H\in\mathcal I$, choose $M\in\mathcal I$ with $K,H\subseteq M$; then
\[
 \Kdown{K}\cup\Kdown{H}
 \subseteq
 \Kdown{M}.
\]
Thus every system is a directed supremum of principal compact systems.  Hence $\KSys(X)$ is algebraic.

Finally, if $\mathcal I$ itself is compact, applying compactness to the directed representation \eqref{eq:KSys-principal-union} gives $K\in\mathcal I$ such that
\[
 \mathcal I\subseteq\Kdown{K}.
\]
Since $K\in\mathcal I$ and $\mathcal I$ is lower, the reverse inclusion holds.  Therefore
\[
 \mathcal I=\Kdown{K}.
\]
This proves \eqref{eq:KSys-compacts}.
\end{proof}

\subsection{Convex Hofmann--Mislove II}

We can now state the second correspondence entirely in terms of convex objects.

\begin{theorem}[Convex Hofmann--Mislove II]\label{thm:HMII}
Let $(X,\mathcal C)$ be a bi-algebraic sober convex space.  For $A\in\mathcal C$ and $\mathfrak G\subseteq\KSys(X)$ define
\[
 \widehat A
 =
 \{\mathcal I\in\KSys(X):\exists K\in\mathcal I,\ A\subseteq K\},
\tag{4.8}\label{eq:Ahat}
\]
and
\[
 \Omega(\mathfrak G)
 =
 \bigcap
 \{K\in\Kc(X):\Kdown{K}\in\mathfrak G\}.
\tag{4.9}\label{eq:Omega}
\]
Then
\[
 {
 \widehat{(\cdot)}:
 \mathcal C^{\mathrm{op}}
 \longleftrightarrow
 \OFilt(\KSys(X))
 :\Omega
 }
\tag{4.10}\label{eq:HMII-iso}
\]
are mutually inverse order isomorphisms.
\end{theorem}

\begin{proof}
We follow the same proof pattern as in \cref{thm:HMI}: first we prove that $A\mapsto\widehat A$ is well defined, then that $\Omega$ is well defined, and finally that the two maps are mutually inverse.

\medskip
\noindent\textbf{Step 1. $A\mapsto\widehat A$ is well defined.}

Fix $A\in\mathcal C$.  We show that $\widehat A$ is a Scott-open filter of the meet-semilattice $\KSys(X)$.

First, $\widehat A$ is nonempty.  By \cref{lem:Kc-intersection}, $X\in\Kc(X)$, and the principal system $\Kdown{X}$ belongs to $\KSys(X)$.  Since $A\subseteq X$ and $X\in\Kdown{X}$,
\[
 \Kdown{X}\in\widehat A.
\]

Next, $\widehat A$ is upper.  Suppose
\[
 \mathcal I\in\widehat A,
 \qquad
 \mathcal I\subseteq\mathcal J\in\KSys(X).
\]
Choose $K\in\mathcal I$ with $A\subseteq K$.  Then $K\in\mathcal J$ as well, so $\mathcal J\in\widehat A$.

We now verify closure under binary meets.  Let
\[
 \mathcal I,\mathcal J\in\widehat A.
\]
Choose $K\in\mathcal I$ and $H\in\mathcal J$ such that
\[
 A\subseteq K,
 \qquad
 A\subseteq H.
\]
By \cref{lem:Kc-intersection}, $K\cap H\in\Kc(X)$.  Since
\[
 K\cap H\subseteq K,H,
\]
lowerness gives
\[
 K\cap H\in\mathcal I\cap\mathcal J.
\]
Moreover $A\subseteq K\cap H$.  By \cref{prop:KSys-domain},
\[
 \mathcal I\wedge\mathcal J
 =
 \mathcal I\cap\mathcal J,
\]
so $\mathcal I\wedge\mathcal J\in\widehat A$.  Thus $\widehat A$ is a filter.

Finally, $\widehat A$ is Scott open.  Let $\{\mathcal I_\lambda\}_{\lambda\in\Lambda}$ be directed in $\KSys(X)$ and suppose
\[
 \bigvee_\lambda\mathcal I_\lambda
 =
 \bigcup_\lambda\mathcal I_\lambda
 \in\widehat A.
\]
Choose
\[
 K\in\bigcup_\lambda\mathcal I_\lambda
\]
with $A\subseteq K$.  Then $K\in\mathcal I_{\lambda_0}$ for some $\lambda_0$, and hence
\[
 \mathcal I_{\lambda_0}\in\widehat A.
\]
Therefore $\widehat A$ is inaccessible by directed suprema.

We have proved
\[
 \widehat A\in\OFilt(\KSys(X)).
\]
Thus $A\mapsto\widehat A$ is well defined.

\medskip
\noindent\textbf{Step 2. $\Omega$ is well defined.}

Let
\[
 \mathfrak G\in\OFilt(\KSys(X)).
\]
Define
\[
 \mathcal S_{\mathfrak G}
 =
 \{K\in\Kc(X):\Kdown{K}\in\mathfrak G\}.
\tag{4.11}\label{eq:SG}
\]
We first show that $\mathcal S_{\mathfrak G}$ is nonempty.

Choose $\mathcal I\in\mathfrak G$.  By \cref{prop:KSys-domain},
\[
 \mathcal I
 =
 \bigvee_{K\in\mathcal I}\Kdown{K},
\]
where the family of principal systems is directed.  Since $\mathfrak G$ is Scott open and contains this supremum, there exists $K\in\mathcal I$ such that
\[
 \Kdown{K}\in\mathfrak G.
\]
Thus $K\in\mathcal S_{\mathfrak G}$.

Next, $\mathcal S_{\mathfrak G}$ is upward closed inside $(\Kc(X),\subseteq)$.  Indeed, suppose
\[
 K\in\mathcal S_{\mathfrak G},
 \qquad
 K\subseteq H\in\Kc(X).
\]
Then
\[
 \Kdown{K}\subseteq\Kdown{H}.
\]
Since $\mathfrak G$ is upper in $\KSys(X)$,
\[
 \Kdown{H}\in\mathfrak G,
\]
and hence $H\in\mathcal S_{\mathfrak G}$.

The family $\mathcal S_{\mathfrak G}$ is also closed under finite intersections.  If $K,H\in\mathcal S_{\mathfrak G}$, then
\[
 \Kdown{K},\Kdown{H}\in\mathfrak G.
\]
Since $\mathfrak G$ is a filter and the meet in $\KSys(X)$ is intersection,
\[
 \Kdown{K}\cap\Kdown{H}
 \in\mathfrak G.
\]
By \cref{lem:Kc-intersection}, $K\cap H\in\Kc(X)$, and directly from the definition of principal systems,
\[
 \Kdown{K}\cap\Kdown{H}
 =
 \Kdown{K\cap H}.
\]
Therefore $K\cap H\in\mathcal S_{\mathfrak G}$.  In particular, $\mathcal S_{\mathfrak G}$ is filtered by inclusion.

Now put
\[
 A_{\mathfrak G}
 =
 \bigcap\mathcal S_{\mathfrak G}.
\]
Since $\mathcal C$ is closed under arbitrary intersections,
\[
 A_{\mathfrak G}\in\mathcal C.
\]
Thus $\Omega(\mathfrak G)=A_{\mathfrak G}$ is well defined.

We need one further fact.  We claim that
\[
 {
 \mathcal S_{\mathfrak G}
 =
 \{K\in\Kc(X):A_{\mathfrak G}\subseteq K\}.
 }
\tag{4.12}\label{eq:SG-supersets}
\]
The inclusion from left to right is immediate from the definition of $A_{\mathfrak G}$.  Conversely, let $H\in\Kc(X)$ satisfy
\[
 A_{\mathfrak G}
 =
 \bigcap\mathcal S_{\mathfrak G}
 \subseteq H.
\]
The family $\mathcal S_{\mathfrak G}$ is nonempty and filtered, and $H$ is co-compact.  Hence there exists $K\in\mathcal S_{\mathfrak G}$ with
\[
 K\subseteq H.
\]
Since $\mathcal S_{\mathfrak G}$ is upward closed, $H\in\mathcal S_{\mathfrak G}$.  This proves \eqref{eq:SG-supersets}.

\medskip
\noindent\textbf{Step 3. The two maps are mutually inverse.}

Let $A\in\mathcal C$.  For $K\in\Kc(X)$ we have
\[
 \Kdown{K}\in\widehat A
 \iff
 A\subseteq K.
\tag{4.13}\label{eq:principal-in-Ahat}
\]
Indeed, if $\Kdown{K}\in\widehat A$, then there exists $H\in\Kdown{K}$ such that
\[
 A\subseteq H\subseteq K,
\]
so $A\subseteq K$.  The converse follows by taking $H=K$.

Therefore
\[
 \Omega(\widehat A)
 =
 \bigcap\{K\in\Kc(X):A\subseteq K\}.
\]
By \cref{prop:Kc-basis}, the right-hand side is exactly $A$.  Hence
\[
 \Omega(\widehat A)=A.
\]

Conversely, let $\mathfrak G\in\OFilt(\KSys(X))$ and put
\[
 A_{\mathfrak G}=\Omega(\mathfrak G).
\]
We show
\[
 \widehat{A_{\mathfrak G}}=\mathfrak G.
\]
First take $\mathcal I\in\mathfrak G$.  As in Step~2, Scott openness of $\mathfrak G$ and the algebraic representation
\[
 \mathcal I
 =
 \bigvee_{K\in\mathcal I}\Kdown{K}
\]
give $K\in\mathcal I$ with $\Kdown{K}\in\mathfrak G$.  Thus $K\in\mathcal S_{\mathfrak G}$, and therefore
\[
 A_{\mathfrak G}\subseteq K.
\]
Hence $\mathcal I\in\widehat{A_{\mathfrak G}}$.  This proves
\[
 \mathfrak G\subseteq\widehat{A_{\mathfrak G}}.
\]

For the reverse inclusion, let $\mathcal I\in\widehat{A_{\mathfrak G}}$.  Choose $K\in\mathcal I$ with
\[
 A_{\mathfrak G}\subseteq K.
\]
By \eqref{eq:SG-supersets}, $K\in\mathcal S_{\mathfrak G}$, so
\[
 \Kdown{K}\in\mathfrak G.
\]
Since $K\in\mathcal I$ and $\mathcal I$ is lower,
\[
 \Kdown{K}\subseteq\mathcal I.
\]
Upperness of the filter $\mathfrak G$ now gives
\[
 \mathcal I\in\mathfrak G.
\]
Thus
\[
 \widehat{A_{\mathfrak G}}\subseteq\mathfrak G,
\]
and equality follows.

Finally, the map $A\mapsto\widehat A$ is order preserving from $\mathcal C^{\mathrm{op}}$ to $\OFilt(\KSys(X))$.  Indeed, if
\[
 A\leq_{\mathcal C^{\mathrm{op}}}B,
\]
then $B\subseteq A$.  Any co-compact convex set containing $A$ also contains $B$, so
\[
 \widehat A\subseteq\widehat B.
\]
Since the two maps are mutually inverse, they are order isomorphisms.
\end{proof}

The theorem gives a genuinely geometric second Hofmann--Mislove correspondence: a convex set is recovered from the Scott-open filter of co-compact convex approximation systems which contain a co-compact witness above it.

\begin{corollary}[Dual form of Convex Hofmann--Mislove II]\label{cor:HMII-dual}
Let $(X,\mathcal C)$ be a bi-algebraic sober convex space.  Define
\[
 \Lambda(\mathcal I)
 =
 \{C\in\mathcal C:\exists K\in\mathcal I,\ C\subseteq K\}
 =
 \bigcup_{K\in\mathcal I}\downarrow_{\mathcal C}K,
\tag{4.14}\label{eq:Lambda-KSys}
\]
for $\mathcal I\in\KSys(X)$, and
\[
 \Theta(\mathfrak F)
 =
 \mathfrak F\cap\Kc(X)
\tag{4.15}\label{eq:Theta-KSys}
\]
for $\mathfrak F\in\OFilt(\mathcal C^{\mathrm{op}})$.  Then
\[
 {
 \Lambda:
 \KSys(X)
 \longleftrightarrow
 \OFilt(\mathcal C^{\mathrm{op}})
 :\Theta
 }
\tag{4.16}\label{eq:HMII-dual-form}
\]
are mutually inverse order isomorphisms.
\end{corollary}

\begin{proof}
We again verify the two maps separately before proving that they are inverse.

\smallskip
\noindent\emph{$\Lambda$ is well defined.}
Let $\mathcal I\in\KSys(X)$.  The set $\Lambda(\mathcal I)$ is nonempty: choose $K\in\mathcal I$, then $K\in\Lambda(\mathcal I)$.

Recall that the order of $\mathcal C^{\mathrm{op}}$ is reverse inclusion.  If $C\in\Lambda(\mathcal I)$ and
\[
 C\leq_{\mathcal C^{\mathrm{op}}}D,
\]
then $D\subseteq C$.  Choose $K\in\mathcal I$ with $C\subseteq K$.  Then $D\subseteq K$, so $D\in\Lambda(\mathcal I)$.  Thus $\Lambda(\mathcal I)$ is upper in $\mathcal C^{\mathrm{op}}$.

Let $C,D\in\Lambda(\mathcal I)$.  Choose $K,H\in\mathcal I$ such that
\[
 C\subseteq K,
 \qquad
 D\subseteq H.
\]
Directedness of $\mathcal I$ gives $M\in\mathcal I$ with
\[
 K\cup H\subseteq M.
\]
Since $M$ is convex,
\[
 C\wedge_{\mathcal C^{\mathrm{op}}}D
 =
 C\vee_{\mathcal C}D
 =
 \co(C\cup D)
 \subseteq M.
\]
Hence the meet belongs to $\Lambda(\mathcal I)$, so $\Lambda(\mathcal I)$ is a filter.

To prove Scott openness, let $\mathcal D\subseteq\mathcal C^{\mathrm{op}}$ be directed and suppose
\[
 \bigvee_{\mathcal C^{\mathrm{op}}}\mathcal D
 =
 \bigcap\mathcal D
 \in\Lambda(\mathcal I).
\]
Choose $K\in\mathcal I$ with
\[
 \bigcap\mathcal D\subseteq K.
\]
Since $K$ is co-compact and $\mathcal D$ is filtered when viewed in $\mathcal C$, there exists $D\in\mathcal D$ with
\[
 D\subseteq K.
\]
Thus $D\in\Lambda(\mathcal I)$.  Hence $\Lambda(\mathcal I)$ is Scott open and
\[
 \Lambda(\mathcal I)\in\OFilt(\mathcal C^{\mathrm{op}}).
\]

\smallskip
\noindent\emph{$\Theta$ is well defined.}
Let $\mathfrak F\in\OFilt(\mathcal C^{\mathrm{op}})$.  We show that
\[
 \Theta(\mathfrak F)=\mathfrak F\cap\Kc(X)
\]
is a nonempty directed lower subset of $(\Kc(X),\subseteq)$.

Choose $C\in\mathfrak F$.  By \cref{prop:Kc-basis}, $\mathcal C^{\mathrm{op}}$ is algebraic with compact basis $\Kc(X)$, and
\[
 C
 =
 \bigvee_{\mathcal C^{\mathrm{op}}}
 \{K\in\Kc(X):C\subseteq K\}.
\]
The compact elements in the displayed set form a directed family in $\mathcal C^{\mathrm{op}}$.  Since $\mathfrak F$ is Scott open and contains their supremum $C$, there exists $K\in\Kc(X)$ such that
\[
 C\subseteq K
 \qquad\text{and}\qquad
 K\in\mathfrak F.
\]
Thus $K\in\Theta(\mathfrak F)$, so $\Theta(\mathfrak F)$ is nonempty.

Suppose $K\in\Theta(\mathfrak F)$ and $H\in\Kc(X)$ satisfies $H\subseteq K$.  In the opposite order,
\[
 K\leq_{\mathcal C^{\mathrm{op}}}H.
\]
Since $\mathfrak F$ is upper, $H\in\mathfrak F$.  Hence $H\in\Theta(\mathfrak F)$, proving lowerness with respect to inclusion.

Finally, let $K,H\in\Theta(\mathfrak F)$.  Since $\mathfrak F$ is a filter,
\[
 B
 :=
 K\wedge_{\mathcal C^{\mathrm{op}}}H
 =
 K\vee_{\mathcal C}H
 =
 \co(K\cup H)
\]
belongs to $\mathfrak F$.  Applying the compact-basis argument once more to $B\in\mathfrak F$, choose $M\in\Kc(X)\cap\mathfrak F$ such that
\[
 B\subseteq M.
\]
Then
\[
 K\cup H\subseteq M,
\]
so $M\in\Theta(\mathfrak F)$ is a common upper bound of $K$ and $H$ in the inclusion order.  Thus $\Theta(\mathfrak F)$ is directed, and
\[
 \Theta(\mathfrak F)\in\KSys(X).
\]

\smallskip
\noindent\emph{The maps are inverse.}
Let $\mathcal I\in\KSys(X)$.  If $K\in\Theta\Lambda(\mathcal I)$, then $K\in\Kc(X)$ and $K\in\Lambda(\mathcal I)$.  Thus there exists $H\in\mathcal I$ with
\[
 K\subseteq H.
\]
Since $\mathcal I$ is lower and $K\in\Kc(X)$, we get $K\in\mathcal I$.  This proves
\[
 \Theta\Lambda(\mathcal I)\subseteq\mathcal I.
\]
The reverse inclusion is immediate because every $K\in\mathcal I$ satisfies $K\subseteq K$.  Hence
\[
 \Theta\Lambda(\mathcal I)=\mathcal I.
\]

Now let $\mathfrak F\in\OFilt(\mathcal C^{\mathrm{op}})$.  Suppose $C\in\Lambda\Theta(\mathfrak F)$.  Then there exists
\[
 K\in\mathfrak F\cap\Kc(X)
\]
with $C\subseteq K$.  Equivalently,
\[
 K\leq_{\mathcal C^{\mathrm{op}}}C.
\]
Upperness of $\mathfrak F$ yields $C\in\mathfrak F$.  Thus
\[
 \Lambda\Theta(\mathfrak F)\subseteq\mathfrak F.
\]
Conversely, if $C\in\mathfrak F$, the compact-basis/Scott-openness argument used above produces $K\in\mathfrak F\cap\Kc(X)$ with $C\subseteq K$.  Hence $C\in\Lambda\Theta(\mathfrak F)$.  Therefore
\[
 \Lambda\Theta(\mathfrak F)=\mathfrak F.
\]

Both maps are plainly order preserving, so they are mutually inverse order isomorphisms.
\end{proof}

\subsection{Convex Hofmann--Mislove III: Lawson double duality}

The geometric dual pair of Convex HM II can now be rewritten purely in terms of the Scott-open-filter operator.  This gives the third level of the present hierarchy.

\begin{theorem}[Convex Hofmann--Mislove III (Lawson double-duality consequence)]\label{thm:HMIII}
Let $(X,\mathcal C)$ be a bi-algebraic sober convex space.  Then
\[
 {
 \mathcal C^{\mathrm{op}}
 \cong
 \OFilt\bigl(\OFilt(\mathcal C^{\mathrm{op}})\bigr).
 }
\tag{4.17}\label{eq:Lawson-recovered}
\]
Moreover $\KSys(X)$ is an algebraic, hence continuous, domain which gives a geometric realization of the first dual $\OFilt(\mathcal C^{\mathrm{op}})$.
\end{theorem}

\begin{proof}
By \cref{cor:HMII-dual},
\[
 \KSys(X)
 \cong
 \OFilt(\mathcal C^{\mathrm{op}}).
\]
An order isomorphism between dcpo meet-semilattices preserves directed suprema, binary meets, and the Scott topology.  Consequently it induces an order isomorphism between their Scott-open filter posets.  Therefore
\[
 \OFilt(\KSys(X))
 \cong
 \OFilt\bigl(\OFilt(\mathcal C^{\mathrm{op}})\bigr).
\]
Combining this with \cref{thm:HMII},
\[
 \mathcal C^{\mathrm{op}}
 \cong
 \OFilt(\KSys(X)),
\]
gives \eqref{eq:Lawson-recovered}.  Algebraicity of $\KSys(X)$ was proved in \cref{prop:KSys-domain}, so it is continuous.
\end{proof}

\begin{remark}
\Cref{thm:HMIII} agrees with the standard Lawson double-duality theorem for continuous lattices; see, for example, \cite[Theorem~IV-2.14]{Gierz2003}.  Thus Convex HM III should be understood as a Lawson consequence of the geometric Convex HM II dual pair, not as a new proof or strengthening of Lawson self-duality.  The specifically convex content is the identification of the first dual with the explicitly constructed hyperspace $\KSys(X)$.
\end{remark}

\begin{example}[A genuinely nonprincipal co-compact system]\label{ex:nonprincipal-KSys}
Let
\[
 P=(\mathbb Z,\max)
\]
with its natural order, and let
\[
 \mathcal C=\Id(P).
\]
For $n\in\mathbb Z$ put
\[
 I_n=(-\infty,n].
\]
Then
\[
 \mathcal C
 =
 \{\emptyset,P\}\cup\{I_n:n\in\mathbb Z\}.
\]
The co-compact convex objects are exactly
\[
 \Kc(P)
 =
 \{P\}\cup\{I_n:n\in\mathbb Z\}.
\]
Indeed, $P$ is trivially co-compact.  If a filtered family of ideals has intersection contained in $I_n$ and no member is contained in $I_n$, then every member contains $I_{n+1}$, forcing the intersection to contain $I_{n+1}$, a contradiction.  Hence each $I_n$ is co-compact.  On the other hand,
\[
 \bigcap_{n\in\mathbb Z}I_n=\emptyset,
\]
while no $I_n$ is empty, so $\emptyset$ is not co-compact.

Every member of $\mathcal C$ is an intersection of co-compact convex supersets; in particular,
\[
 \emptyset=\bigcap_{n\in\mathbb Z}I_n.
\]
Thus $\mathcal C^{\mathrm{op}}$ is algebraic, and $\mathcal C$ is bi-algebraic because it is an ideal lattice and hence algebraic.

Now consider
\[
 \mathcal I
 =
 \{I_n:n\in\mathbb Z\}.
\]
This family is lower and directed in $(\Kc(P),\subseteq)$, so
\[
 \mathcal I\in\KSys(P).
\]
It has no largest element because
\[
 I_n\subsetneq I_{n+1}
 \qquad(n\in\mathbb Z).
\]
Hence $\mathcal I$ is not principal.  This shows that a single co-compact convex object does not in general suffice to represent a point of the first dual; nonprincipal co-compact systems are genuinely necessary.
\end{example}

\section{Directed residual compactness}\label{sec:DRC}

We now express dual continuity entirely in the specialization semilattice.

\subsection{Residual sets}

Let $P$ be a join-semilattice, $A\in\Idp(P)$, and $p\notin A$.

\begin{definition}
The \emph{residual of $p$ relative to $A$} is
\[
 {
 R_A(p)=\{x\in P:\exists a\in A,\ p\leq a\vee x\}.
 }
\tag{5.1}
\]
\end{definition}

The key algebraic observation is the following.

\begin{lemma}[Residual membership lemma]\label{lem:residual-membership}
For every $I\in\Id(P)$,
\[
 {
 p\in A\vee I
 \iff
 I\cap R_A(p)\neq\emptyset.
 }
\tag{5.2}
\]
\end{lemma}

\begin{proof}
If $I=\emptyset$, then $A\vee I=A$ and both sides are false because $p\notin A$.  Assume $I\neq\emptyset$.

If $x\in I\cap R_A(p)$, choose $a\in A$ with $p\leq a\vee x$; then $p\in A\vee I$.

Conversely, suppose $p\in A\vee I$.  By the description of joins in an ideal lattice, $p$ lies below a finite join of elements of $A\cup I$.  At least one term from $I$ is needed, for otherwise $p\in A$.  Joining all terms from $I$ gives an element $x\in I$.  Joining all terms from $A$ gives an element $a\in A$; if no term from $A$ occurs, choose any $a\in A$, which can only enlarge the join.  Hence
\[
 p\leq a\vee x
\]
for some $a\in A$ and $x\in I$, and therefore $x\in I\cap R_A(p)$.
\end{proof}

\subsection{The ideal-complement topology}

For every ideal $I\in\Id(P)$ put
\[
 U_I=P\setminus I.
\]
Then $U_I$ is an upper subset and
\[
 x\vee y\in U_I
 \iff
 x\in U_I\text{ or }y\in U_I.
\tag{5.3}
\]
Conversely, every upper subset satisfying~(5.3) is the complement of an ideal.

\begin{definition}
The \emph{ideal-complement topology} $\tauI(P)$ is the topology generated by the subbasis
\[
 \mathcal S(P)=\{P\setminus I:I\in\Id(P)\}.
\]
\end{definition}

When $P$ is the specialization semilattice of a sober convex space $(X,\mathcal C)$, \cref{thm:YZ} gives
\[
 \mathcal S(P)=\{X\setminus C:C\in\mathcal C\}.
\]
Thus $\tauI(P)$ is intrinsic to the convex structure: all convex sets are closed subbasic sets.

\begin{definition}[Directed residual compactness]\label{def:DRC}
A join-semilattice $P$ satisfies the \emph{directed residual compactness property} (DRC) if, for every nonempty ideal $A\in\Idp(P)$ and every $p\notin A$, the residual $R_A(p)$ is compact in $\tauI(P)$.

Equivalently, whenever
\[
 R_A(p)\subseteq\bigcup_{\lambda\in\Lambda}(P\setminus I_\lambda),
\tag{5.4}
\]
there are $\lambda_1,\ldots,\lambda_n$ such that
\[
 R_A(p)\subseteq\bigcup_{k=1}^n(P\setminus I_{\lambda_k}).
\]
\end{definition}

The equivalence between the subbasic formulation and ordinary compactness follows from the Alexander subbase theorem.

\subsection{The characterization theorem}

\begin{theorem}[Residual characterization]\label{thm:DRC-characterization}
For every join-semilattice $P$, the following are equivalent:
\begin{enumerate}[label=(\roman*)]
\item $\Id(P)$ is lower continuous;
\item $\Id(P)$ is dually algebraic;
\item $\Id(P)^{\mathrm{op}}$ is continuous;
\item $P$ satisfies DRC.
\end{enumerate}
\end{theorem}

\begin{proof}
By \cref{prop:Id-algebraic}, $\Id(P)$ is algebraic.  Hence (i)$\Rightarrow$(ii) follows from \cref{thm:alg-lc-dualalg}; (ii)$\Rightarrow$(iii) is immediate; and (iii)$\Rightarrow$(i) follows because a continuous lattice is meet-continuous, applied to $\Id(P)^{\mathrm{op}}$.

It remains to prove (i)$\Leftrightarrow$(iv).

Assume first that $\Id(P)$ is lower continuous.  Fix $A\in\Idp(P)$ and $p\notin A$, and suppose
\[
 R_A(p)\subseteq\bigcup_{\lambda\in\Lambda}(P\setminus I_\lambda)
\]
with no finite subcover.  For each finite $F\subseteq\Lambda$ put
\[
 J_F=\bigcap_{\lambda\in F}I_\lambda,
\]
where $J_\emptyset=P$ if $P$ itself is admitted as the top ideal.  Failure of finite subcovers gives
\[
 R_A(p)\cap J_F\neq\emptyset
\]
for every finite $F$.  By \cref{lem:residual-membership},
\[
 p\in A\vee J_F
\]
for every $F$.  The family $(J_F)$ is downward directed, hence lower continuity yields
\[
 p\in\bigcap_F(A\vee J_F)
   =A\vee\bigcap_FJ_F
   =A\vee\bigcap_{\lambda\in\Lambda}I_\lambda.
\]
Applying \cref{lem:residual-membership} again gives
\[
 R_A(p)\cap\bigcap_{\lambda\in\Lambda}I_\lambda\neq\emptyset,
\]
contradicting the assumed cover.  Thus DRC holds.

Conversely, suppose DRC.  Let $A\in\Id(P)$ and let $\mathcal D\subseteq\Id(P)$ be nonempty and downward directed.  If $A=\emptyset$, then
\[
 A\vee\bigcap\mathcal D=\bigcap\mathcal D
 =\bigcap_{I\in\mathcal D}(A\vee I),
\]
so there is nothing to prove.  Assume $A\neq\emptyset$.  The inclusion
\[
 A\vee\bigcap\mathcal D
 \subseteq
 \bigcap_{I\in\mathcal D}(A\vee I)
\tag{5.5}
\]
is automatic.  Take
\[
 p\in\bigcap_{I\in\mathcal D}(A\vee I).
\]
If $p\in A$, then $p\in A\vee\bigcap\mathcal D$.  Assume $p\notin A$.  By \cref{lem:residual-membership},
\[
 I\cap R_A(p)\neq\emptyset
 \qquad(I\in\mathcal D).
\tag{5.6}
\]
If
\[
 R_A(p)\cap\bigcap\mathcal D=\emptyset,
\]
then
\[
 R_A(p)\subseteq\bigcup_{I\in\mathcal D}(P\setminus I).
\]
DRC gives $I_1,\ldots,I_n\in\mathcal D$ such that
\[
 R_A(p)\cap I_1\cap\cdots\cap I_n=\emptyset.
\]
Because $\mathcal D$ is downward directed, there is $J\in\mathcal D$ with
\[
 J\subseteq I_1\cap\cdots\cap I_n,
\]
contradicting~(5.6).  Hence
\[
 R_A(p)\cap\bigcap\mathcal D\neq\emptyset,
\]
and another use of \cref{lem:residual-membership} gives
\[
 p\in A\vee\bigcap\mathcal D.
\]
Thus equality holds in~(5.5), proving lower continuity.
\end{proof}

\begin{corollary}[Exact threshold for the higher HM layer]\label{cor:threshold}
Let $(X,\mathcal C)$ be a sober convex space with specialization join-semilattice $P$.  Then the following are equivalent:
\begin{enumerate}[label=(\alph*)]
\item $\mathcal C^{\mathrm{op}}$ is continuous;
\item $\mathcal C$ is bi-algebraic;
\item $P$ satisfies DRC.
\end{enumerate}
Consequently DRC is exactly the specialization-semilattice condition under which the geometric Convex HM II correspondence of \cref{thm:HMII}, its dual form \cref{cor:HMII-dual}, and hence the Lawson Convex HM III theorem \cref{thm:HMIII} are available.
\end{corollary}

\subsection{Convex formulation of DRC}

Let $(X,\mathcal C)$ be sober.  For nonempty $A\in\mathcal C$ and $p\notin A$ define
\[
 {
 \Res_A(p)
 =
 \{x\in X:\exists a\in A,\ p\in\co\{a,x\}\}.
 }
\tag{5.7}
\]
By \cref{thm:YZ}, $\Res_A(p)=R_A(p)$ in the specialization semilattice.

\begin{theorem}[Convex residual criterion]\label{thm:convex-residual}
For a sober convex space $(X,\mathcal C)$, the following are equivalent:
\begin{enumerate}[label=(\roman*)]
\item $\mathcal C^{\mathrm{op}}$ is continuous;
\item the convex lower-continuity identity~\eqref{eq:convex-LC} holds;
\item for every nonempty $A\in\mathcal C$ and $p\notin A$, the set $\Res_A(p)$ is compact in the topology generated by
\[
 \{X\setminus C:C\in\mathcal C\}.
\]
\end{enumerate}
\end{theorem}

\section{Comparison with MCRP and examples}\label{sec:MCRP}

We recall the standard join-cover terminology in a form used below.  Let $p\in P$ and let $E\subseteq P$ be finite.  The set $E$ is a \emph{join-cover} of $p$ if
\[
 p\leq\bigvee E.
\]
It is \emph{nontrivial} if $p\nleq e$ for every $e\in E$.  For finite subsets $E,F\subseteq P$, write
\[
 E\leq_{\mathrm{ref}}F
\]
when every $e\in E$ lies below some $f\in F$.

A nontrivial finite join-cover $E$ of $p$ is a \emph{minimal join-cover} if, for every join-cover $X$ of $p$ satisfying $X\leq_{\mathrm{ref}}E$, one has $E\subseteq X$.  We denote the set of minimal nontrivial join-covers of $p$ by $\mathcal M(p)$.  The semilattice $P$ satisfies the \emph{weak minimal join-cover refinement property} (WMCRP) if every nontrivial finite join-cover of every $p$ is refined by some member of $\mathcal M(p)$.  It satisfies the \emph{minimal join-cover refinement property} (MCRP) if it satisfies WMCRP and $\mathcal M(p)$ is finite for every $p$.  See Wehrung~\cite{Wehrung2005}.

Wehrung's theorem gives the first implication in the next result.

\begin{proposition}\label{prop:MCRP-DRC}
For every join-semilattice $P$,
\[
 {
 \MCRP\Longrightarrow\DRC.
 }
\]
\end{proposition}

\begin{proof}
By~\cite[Corollary~6.3]{Wehrung2005}, MCRP implies that $\Id(P)$ is bi-algebraic.  Apply \cref{thm:DRC-characterization}.
\end{proof}

The implication is strict.

\begin{example}[Infinite height-two lattice]\label{ex:infinite-diamond}
Let
\[
 P_\infty=\{0,1\}\cup\{a_n:n\in\mathbb N\},
\]
with
\[
 0<a_n<1,
 \qquad
 a_m\vee a_n=1\quad(m\neq n).
\]
The ideals are exactly
\[
 \emptyset,\quad \{0\},\quad \{0,a_n\}\ (n\in\mathbb N),\quad P_\infty.
\tag{6.1}
\]
Every element of $\Id(P_\infty)$ is dually compact.  We verify this explicitly.

For $P_\infty$ the assertion is immediate.  For $\emptyset$, if a downward directed family has empty intersection, then one of its members must be empty, since every nonempty ideal contains $0$.  Thus $\emptyset$ is dually compact.

Consider $\{0\}$.  Suppose that $\mathcal D$ is downward directed, $\bigcap\mathcal D\subseteq\{0\}$, and no $D\in\mathcal D$ is contained in $\{0\}$.  Every member different from $P_\infty$ is then a branch ideal $\{0,a_m\}$.  If two distinct branches occur, downward directedness gives a member contained in their intersection $\{0\}$, a contradiction.  Hence at most one branch can occur; but then the total intersection contains its atom, again a contradiction.  Therefore some $D\in\mathcal D$ is contained in $\{0\}$.

Finally fix $n$.  Suppose $\bigcap\mathcal D\subseteq\{0,a_n\}$ while no member is contained in $\{0,a_n\}$.  Any member different from $P_\infty$ must be a branch $\{0,a_m\}$ with $m\neq n$.  Two different such branches would force a member of $\mathcal D$ below their intersection $\{0\}$, contradicting the assumption; a single persistent branch would force its atom into the total intersection, also a contradiction.  Hence $\{0,a_n\}$ is dually compact.

Thus every element of $\Id(P_\infty)$ is dually compact, so $\Id(P_\infty)$ is dually algebraic and $P_\infty$ satisfies DRC.  On the other hand, $1$ has infinitely many minimal nontrivial join-covers
\[
 \{a_m,a_n\},\qquad m\neq n.
\]
Therefore $P_\infty$ does not satisfy MCRP.
\end{example}

Thus
\[
 {
 \MCRP\Longrightarrow\DRC
 }
\]
is a strict implication in general.

\subsection{Finite residual generation is still too strong}

A natural sufficient condition stronger than DRC is the following.

\begin{definition}
A join-semilattice has the \emph{finite residual generation property} (FRG) if for every nonempty ideal $A$ and every $p\notin A$ there exist $r_1,\ldots,r_n\in R_A(p)$ such that
\[
 R_A(p)=\uparrow r_1\cup\cdots\cup\uparrow r_n.
\]
\end{definition}

Clearly
\[
 \FRG\Longrightarrow\DRC,
\]
because every subbasic open cover of a finitely generated upper set is reduced to finitely many generators.

The implication is strict.  In \cref{ex:infinite-diamond}, take
\[
 A=\{0,a_0\},\qquad p=a_1.
\]
Then
\[
 R_A(a_1)=\{1\}\cup\{a_n:n\neq0\},
\]
which has infinitely many minimal elements and is not finitely generated as an upper set, while DRC still holds.

\subsection{A Boolean obstruction and the necessity of nonprincipal ideals}

\begin{example}[Infinite Boolean algebra]\label{ex:boolean-infinite}
Let
\[
 B=\mathcal P(\mathbb N)
\]
with join $\cup$.  Let $A=\Fin$ be the ideal of finite subsets.  For
\[
 T_n=\{n,n+1,n+2,\ldots\}
\]
put
\[
 I_n={\downarrow}T_n=\{S\subseteq\mathbb N:S\subseteq T_n\}.
\]
Then
\[
 I_{n+1}\subseteq I_n,
 \qquad
 \bigcap_n I_n=\{\emptyset\}.
\]
For every $n$,
\[
 A\vee I_n=B.
\]
Indeed every $S\subseteq\mathbb N$ decomposes as
\[
 S=(S\cap\{0,\ldots,n-1\})\cup(S\cap T_n),
\]
where the first summand belongs to $A$ and the second to $I_n$.  Consequently
\[
 \bigcap_n(A\vee I_n)=B,
\]
whereas
\[
 A\vee\bigcap_n I_n=A.
\]
Hence $\Id(B)$ is not lower continuous and $B$ fails DRC.
\end{example}

The same example proves that one cannot test DRC only on principal ideals.

\begin{proposition}\label{prop:principal-not-enough}
In the Boolean semilattice $B=\mathcal P(\mathbb N)$, every principal residual has a least element, although DRC fails.
\end{proposition}

\begin{proof}
For $A={\downarrow}a$,
\[
 p\subseteq a\cup x
 \iff
 p\setminus a\subseteq x,
\]
so
\[
 R_{{\downarrow}a}(p)=\uparrow(p\setminus a).
\]
Thus principal residuals are as compact as possible, while \cref{ex:boolean-infinite} shows that the nonprincipal ideal $\Fin$ destroys lower continuity.
\end{proof}

\begin{remark}
This example exhibits the genuinely infinitary nature of DRC.  Any exact characterization must be capable of detecting nonprincipal ideals; finite or principal join-cover tests alone cannot suffice in general.
\end{remark}

\section{The distributive pointed case}\label{sec:distributive}

We now impose distributivity and a least element.  A $(\vee,0)$-semilattice $P$ is \emph{distributive} if
\[
 c\leq a\vee b
\]
implies that there exist $a'\leq a$ and $b'\leq b$ with
\[
 c=a'\vee b'.
\tag{7.1}
\]
Equivalently, the conventional ideal lattice $\Idp(P)$ is distributive.

A nonzero $j\in P$ is join-irreducible if $j=x\vee y$ implies $j=x$ or $j=y$.  In a distributive semilattice, every join-irreducible is join-prime.

\begin{definition}
A distributive $(\vee,0)$-semilattice is \emph{strongly distributive} if every element is a finite join of join-irreducible elements.
\end{definition}

This terminology and its lower-set representation are standard; see R\r{u}\v{z}i\v{c}ka~\cite[Lemma~1.2]{Ruzicka2003}.

Because our convention adjoins the empty ideal, we record a small technical lemma that will also be used for the way-below relation.

\begin{lemma}[Adjoining the empty ideal]\label{lem:adjoin-empty}
Let $P$ be a join-semilattice with least element $0$.  Then $\Idp(P)$ is the interval $[\{0\},P]$ of $\Id(P)$, and
\[
 \Id(P)\text{ is lower continuous}
 \quad\Longleftrightarrow\quad
 \Idp(P)\text{ is lower continuous}.
\]
Consequently $\Id(P)$ is bi-algebraic if and only if $\Idp(P)$ is bi-algebraic.
\end{lemma}

\begin{proof}
The forward implication follows because intervals of lower-continuous complete lattices are lower continuous.  Conversely assume that $\Idp(P)$ is lower continuous.  Let $A\in\Id(P)$ and let $\mathcal D\subseteq\Id(P)$ be nonempty and downward directed.  If $A=\emptyset$, the lower-continuity identity is tautological.  If $\emptyset\in\mathcal D$, then $\bigcap\mathcal D=\emptyset$ and the term indexed by $\emptyset$ forces
\[
 \bigcap_{D\in\mathcal D}(A\vee D)=A=A\vee\bigcap\mathcal D.
\]
Otherwise $A\neq\emptyset$ and every member of $\mathcal D$ lies in $\Idp(P)$; their intersection contains $0$, so the required equality is exactly the lower-continuity equality in $\Idp(P)$.  This proves the equivalence.  Both ideal lattices are algebraic, so \cref{thm:alg-lc-dualalg} and its dual converse give the final assertion.
\end{proof}

\begin{theorem}[Collapse theorem in the distributive pointed case]\label{thm:collapse}
Let $P$ be a distributive $(\vee,0)$-semilattice.  The following are equivalent:
\begin{enumerate}[label=(\roman*)]
\item $P$ satisfies DRC;
\item $\Id(P)$ is bi-algebraic;
\item $P$ is strongly distributive;
\item every $p\in P$ is a finite join of join-prime elements;
\item $P$ satisfies MCRP.
\end{enumerate}
\end{theorem}

\begin{proof}
The equivalence of (i) and (ii) follows from \cref{thm:DRC-characterization} because $\Id(P)$ is always algebraic.

We next prove (ii)$\Leftrightarrow$(iii).  By \cref{lem:adjoin-empty}, we may work with the conventional nonempty ideal lattice $L=\Idp(P)$.  Since $P$ is distributive, $L$ is an algebraic distributive lattice and its compact-element semilattice is naturally isomorphic to $P$ via $p\mapsto{\downarrow}p$.  A classical theorem on doubly algebraic distributive lattices says that a distributive lattice is doubly algebraic exactly when it is isomorphic to the lattice of all lower sets of a poset; see, for example, Davey--Priestley~\cite[Theorem~10.29]{DaveyPriestley2002}.  Thus if (ii) holds, $L\cong\Low(Q)$ for some poset $Q$.  The compact elements of $\Low(Q)$ are the finitely generated lower sets, and every such element is a finite join of principal lower sets, which are join-irreducible.  Hence $K(L)\cong P$ is strongly distributive.

Conversely, if $P$ is strongly distributive, R\r{u}\v{z}i\v{c}ka's lower-set representation~\cite[Lemma~1.2]{Ruzicka2003} gives
\[
 \Idp(P)\cong\Low(\J(P)).
\]
The lattice $\Low(\J(P))$ is algebraic, and its opposite is isomorphic by complementation to the lattice of upper sets $\Up(\J(P))$, which is algebraic as well.  Thus $\Idp(P)$ is doubly algebraic, and \cref{lem:adjoin-empty} gives (ii).

In a distributive semilattice every nonzero join-irreducible is join-prime.  Indeed, if $j\leq a\vee b$, distributivity gives $j=a'\vee b'$ with $a'\leq a$ and $b'\leq b$, and join-irreducibility implies $j=a'$ or $j=b'$.  Hence (iii) and (iv) are equivalent, with $0$ represented by the empty join.

We prove (iv)$\Rightarrow$(v).  Let
\[
 p=j_1\vee\cdots\vee j_n
\]
be an irredundant decomposition into join-prime elements and put $\Sigma(p)=\{j_1,\ldots,j_n\}$.  Irredundancy makes $\Sigma(p)$ an antichain.  If $E$ is any finite join-cover of $p$, then for each $j\in\Sigma(p)$, join-primality yields $e\in E$ with $j\leq e$; hence
\[
 \Sigma(p)\leq_{\mathrm{ref}}E.
\]
If $p$ itself is join-prime, every finite join-cover contains an element above $p$, so there is no nontrivial join-cover.  Suppose therefore that $p$ is not join-prime.  Then $\Sigma(p)$ is a nontrivial join-cover.  To see that it is minimal in the standard sense, let $Y$ be a join-cover of $p$ with $Y\leq_{\mathrm{ref}}\Sigma(p)$.  The universal refinement property just proved gives $\Sigma(p)\leq_{\mathrm{ref}}Y$.  For $j\in\Sigma(p)$ choose $y\in Y$ and $j'\in\Sigma(p)$ such that
\[
 j\leq y\leq j'.
\]
Since $\Sigma(p)$ is an antichain, $j=j'$, whence $y=j$.  Thus $j\in Y$ for every $j\in\Sigma(p)$, so $\Sigma(p)\subseteq Y$.  Therefore $\Sigma(p)$ is a minimal join-cover, and it refines every nontrivial finite join-cover of $p$.  Moreover it is the only minimal nontrivial join-cover of $p$.  Hence MCRP holds.

Finally, (v)$\Rightarrow$(ii) is Wehrung's theorem~\cite[Corollary~6.3]{Wehrung2005}, together with \cref{thm:DRC-characterization}.
\end{proof}

\begin{corollary}\label{cor:dist-equivalence}
For distributive $(\vee,0)$-semilattices,
\[
 {
 \DRC
 \iff
 \MCRP
 \iff
 \text{finite join-prime support}.
 }
\]
Thus the strict gap between MCRP and DRC in \cref{ex:infinite-diamond} is a non-distributive phenomenon.
\end{corollary}

\subsection{Canonical finite prime support}

Under the hypotheses of \cref{thm:collapse}, let $\J(P)$ be the poset of nonzero join-prime elements.

\begin{proposition}[Canonical prime support]\label{prop:canonical-support}
For every $p\in P$, the set
\[
 \Sigma(p)=\operatorname{Max}(\J(P)\cap{\downarrow}p)
\]
is finite and satisfies
\[
 p=\bigvee\Sigma(p),
\]
where $\Sigma(0)=\emptyset$.  Moreover every join-prime $q\leq p$ lies below some member of $\Sigma(p)$.  Consequently $\Sigma(p)$ is the unique irredundant finite join-prime support of $p$ and refines every finite join-cover of $p$.
\end{proposition}

\begin{proof}
Choose an irredundant finite join-prime decomposition
\[
 p=j_1\vee\cdots\vee j_n.
\]
If $q\in\J(P)$ and $q\leq p$, join-primality gives $q\leq j_i$ for some $i$.  Hence every maximal join-prime below $p$ is one of the finitely many $j_i$.  Conversely, irredundancy implies that no $j_i$ lies strictly below another $j_k$, so each $j_i$ is maximal among join-primes below $p$.  Therefore
\[
 \Sigma(p)=\{j_1,\ldots,j_n\}.
\]
This proves finiteness, the join formula, and uniqueness.  If $E$ is a finite join-cover of $p$, then each $j\in\Sigma(p)$ lies below some member of $E$ by join-primality, so $\Sigma(p)\leq_{\mathrm{ref}}E$.
\end{proof}

\subsection{Explicit residuals}

Let $A\in\Idp(P)$ and $p\notin A$.  Define
\[
 {
 \rho_A(p)=\bigvee\{j\in\Sigma(p):j\notin A\},
 }
\tag{7.2}
\]
with the convention that the empty join is $0$.  (For $p\notin A$ the displayed set is in fact nonempty, but the convention is useful uniformly.)

\begin{proposition}[Principal residual formula]\label{prop:principal-residual}
Under the hypotheses of \cref{thm:collapse},
\[
 {
 R_A(p)=\uparrow\rho_A(p).
 }
\tag{7.3}
\]
\end{proposition}

\begin{proof}
Suppose $x\in R_A(p)$.  Then $p\leq a\vee x$ for some $a\in A$.  For every $j\in\Sigma(p)\setminus A$,
\[
 j\leq p\leq a\vee x.
\]
Join-primality implies $j\leq a$ or $j\leq x$.  The first alternative would put $j$ in the lower set $A$, a contradiction.  Thus $j\leq x$ for every such $j$, so $\rho_A(p)\leq x$.

Conversely set
\[
 a_0=\bigvee(\Sigma(p)\cap A)\in A.
\]
If $\rho_A(p)\leq x$, then
\[
 p=a_0\vee\rho_A(p)\leq a_0\vee x,
\]
so $x\in R_A(p)$.
\end{proof}

\begin{corollary}
In the strongly distributive case every residual has a least element.  Consequently it is supercompact with respect to covers by upper subsets.
\end{corollary}

\begin{example}[Finite-subset semilattices]\label{ex:finite-subsets}
Let $S$ be any set and let $P=\Fin(S)$ be the semilattice of finite subsets of $S$, including $\emptyset$, with union as join.  The nonzero join-prime elements are precisely the singletons, so
\[
 \Sigma(F)=\{\{s\}:s\in F\}
\]
for every finite $F\subseteq S$.  Every nonempty ideal is of the form
\[
 \Fin(T)=\{F\in\Fin(S):F\subseteq T\}
\]
for a unique $T\subseteq S$, and hence $\Idp(P)\cong\mathcal P(S)$.  In particular $P$ satisfies DRC.  If $A=\Fin(T)$ and $p\nsubseteq T$, then
\[
 \rho_A(p)=p\setminus T,
 \qquad
 R_A(p)=\{x\in\Fin(S):p\setminus T\subseteq x\}.
\]
Thus the residual formula reduces here to ordinary set difference.
\end{example}

This also gives a dual relative pseudocomplement for principal ideals.  For $a,p\in P$, put
\[
 p\setminus a
 =
 \bigvee\{j\in\Sigma(p):j\nleq a\}.
\]
Then
\[
 p\setminus a\leq x
 \iff
 p\leq a\vee x.
\]
The Boolean example \cref{ex:boolean-infinite} shows that the existence of such binary residuals for principal ideals is much weaker than DRC: what matters globally is compatibility with arbitrary ideals and filtered limits.

\section{The way-below relation and residual approximation}\label{sec:waybelow}

The previous sections identify exactly when $\mathcal C^{\mathrm{op}}$ is continuous.  We now make its approximation relation explicit.

\subsection{A general relative compact-containment formula}

Let $(X,\mathcal C)$ be sober and $A,B\in\mathcal C$.  By definition,
\[
 A\ll_{\mathcal C^{\mathrm{op}}}B
\]
means that $B\subseteq A$ and, for every filtered $\mathcal D\subseteq\mathcal C$,
\[
 \bigcap\mathcal D\subseteq B
 \Longrightarrow
 \exists D\in\mathcal D\text{ with }D\subseteq A.
\tag{8.1}
\]
Taking complements yields the following useful reformulation.

\begin{proposition}[Relative compact containment]\label{prop:relative-compact}
For $A,B\in\mathcal C$,
\[
 A\ll_{\mathcal C^{\mathrm{op}}}B
\]
if and only if $B\subseteq A$ and the following holds: whenever
\[
 X\setminus B
 \subseteq
 \bigcup_{\lambda\in\Lambda}(X\setminus C_\lambda),
\tag{8.2}
\]
there exist finitely many indices $\lambda_1,\ldots,\lambda_n$ such that
\[
 X\setminus A
 \subseteq
 \bigcup_{k=1}^n(X\setminus C_{\lambda_k}).
\tag{8.3}
\]
\end{proposition}

\begin{proof}
Finite intersections of the $C_\lambda$ form a filtered family, and
\[
 X\setminus B\subseteq\bigcup_\lambda(X\setminus C_\lambda)
 \iff
 \bigcap_\lambda C_\lambda\subseteq B.
\]
Similarly,~(8.3) is equivalent to
\[
 C_{\lambda_1}\cap\cdots\cap C_{\lambda_n}\subseteq A.
\]
For the implication from the cover condition to~(8.1), if $\mathcal D$ is filtered and finitely many $D_1,\ldots,D_n\in\mathcal D$ have intersection contained in $A$, filteredness provides $D\in\mathcal D$ with
\[
 D\subseteq D_1\cap\cdots\cap D_n\subseteq A.
\]
Conversely, starting from an arbitrary family $(C_\lambda)$, its finite intersections form a filtered family, so~(8.1) yields a finite intersection contained in $A$.  This proves the equivalence.
\end{proof}

\subsection{Co-compact interpolation under DRC}

Assume now that DRC holds.  Then $\mathcal C^{\mathrm{op}}$ is algebraic by \cref{thm:DRC-characterization}.  By \cref{prop:Kc-basis}, its compact elements are exactly the co-compact convex objects $\Kc(X)$.

\begin{theorem}[Co-compact interpolation]\label{thm:cocompact-interpolation}
Let $(X,\mathcal C)$ be a bi-algebraic sober convex space.  For $A,B\in\mathcal C$,
\[
 {
 A\ll_{\mathcal C^{\mathrm{op}}}B
 \iff
 \exists K\in\mathcal C\text{ co-compact with }
 B\subseteq K\subseteq A.
 }
\tag{8.4}
\]
\end{theorem}

\begin{proof}
In any algebraic dcpo $L$,
\[
 x\ll y
 \iff
 \exists k\in\K(L)\text{ with }x\leq k\leq y.
\]
Apply this to $L=\mathcal C^{\mathrm{op}}$ and translate the order back to inclusion.
\end{proof}

Thus dual approximation has a direct convex meaning: $A$ approximates $B$ precisely when there is a co-compact convex set interpolating between them.

\subsection{A finite residual formula in the strongly distributive case}

We first isolate the second effect of our empty-ideal convention.

\begin{lemma}[Way-below and the adjoined empty ideal]\label{lem:waybelow-empty}
Let $P$ have a least element $0$.  For nonempty ideals $A,B\in\Idp(P)$,
\[
 A\ll_{\Id(P)^{\mathrm{op}}}B
 \quad\Longleftrightarrow\quad
 A\ll_{\Idp(P)^{\mathrm{op}}}B.
\]
\end{lemma}

\begin{proof}
One implication follows by testing only filtered families of nonempty ideals.  Conversely assume the right-hand relation and let $\mathcal D\subseteq\Id(P)$ be filtered with $\bigcap\mathcal D\subseteq B$.  If $\emptyset\in\mathcal D$, then $\emptyset\subseteq A$ already witnesses the way-below condition.  Otherwise every member of $\mathcal D$ is nonempty; since all nonempty ideals contain $0$, their intersection is also nonempty.  Thus $\mathcal D$ is a filtered family in $\Idp(P)$ with the same infimum, and the assumed way-below relation yields $D\in\mathcal D$ with $D\subseteq A$.
\end{proof}

Assume from now on that the specialization semilattice $P$ is a strongly distributive $(\vee,0)$-semilattice.  For nonempty ideals the standard representation gives
\[
 \Idp(P)\cong\Low(\J(P)),
\]
and, after taking complements,
\[
 \Idp(P)^{\mathrm{op}}\cong\Up(\J(P)).
\]
The compact elements of $\Up(\J(P))$ are precisely the finitely generated upper sets
\[
 \uparrow F=\bigcup_{j\in F}\uparrow j,
 \qquad F\subseteq\J(P)\text{ finite}.
\]

For a nonempty ideal $B$ and $j\in\J(P)\setminus B$ one has
\[
 {
 R_B(j)=\uparrow j.
 }
\tag{8.5}
\]
Indeed, if $j\leq b\vee x$ for some $b\in B$, join-primality gives $j\leq b$ or $j\leq x$; the first alternative is impossible because $B$ is lower and $j\notin B$.

\begin{theorem}[Finite residual formula for $\ll$]\label{thm:finite-residual-waybelow}
Let $(X,\mathcal C)$ be a sober convex space whose specialization join-semilattice is a strongly distributive $(\vee,0)$-semilattice.  Let $A,B\in\mathcal C$ be nonempty and $B\subseteq A$.  Then the following are equivalent:
\begin{enumerate}[label=(\roman*)]
\item $A\ll_{\mathcal C^{\mathrm{op}}}B$;
\item there exist finitely many join-prime points $j_1,\ldots,j_n\notin B$ such that
\[
 X\setminus A
 \subseteq
 \bigcup_{i=1}^n\uparrow j_i
 \subseteq
 X\setminus B;
\tag{8.6}\label{eq:finite-residual-cover}
\]
\item there exist finitely many join-prime points $j_1,\ldots,j_n\notin B$ such that
\[
 {
 X\setminus A
 \subseteq
 \bigcup_{i=1}^n\Res_B(j_i).
 }
\tag{8.7}
\]
\end{enumerate}
\end{theorem}

\begin{proof}
By \cref{lem:waybelow-empty}, the way-below relation between the nonempty ideals $A$ and $B$ may be computed in $\Idp(P)^{\mathrm{op}}$.  Under the isomorphism
\[
 \Idp(P)^{\mathrm{op}}\cong\Up(\J(P)),
\]
$A$ corresponds to
\[
 U_A=\J(P)\setminus A,
\]
and $B$ corresponds to $U_B=\J(P)\setminus B$.  Since $\Up(\J(P))$ is algebraic,
\[
 U_A\ll U_B
\]
if and only if there is a finite $F\subseteq\J(P)$ with
\[
 U_A\subseteq\uparrow F\subseteq U_B.
\tag{8.8}
\]
Writing $F=\{j_1,\ldots,j_n\}$ gives $j_i\notin B$.

We now pass from join-prime points to all points.  If $x\notin A$, write $x$ as a finite join of join-prime elements.  If all of them belonged to $A$, then ideal closure would give $x\in A$, a contradiction.  Hence some join-prime $q\leq x$ lies outside $A$.  From~(8.8), some $j_i\leq q\leq x$, so $x\in\uparrow j_i$.  This proves~(8.6).  Conversely~(8.6) restricted to join-prime points gives~(8.8).

Finally,~(8.5) identifies $\uparrow j_i$ with $\Res_B(j_i)$, proving the equivalence with~(8.7).
\end{proof}

\begin{corollary}[Explicit co-compact interpolant]\label{cor:explicit-K}
Under the assumptions of \cref{thm:finite-residual-waybelow}, if $F=\{j_1,\ldots,j_n\}$ witnesses $A\ll B$, then
\[
 K_F
 =
 X\setminus\bigcup_{j\in F}\uparrow j
\]
is a co-compact convex set satisfying
\[
 B\subseteq K_F\subseteq A.
\]
\end{corollary}

\begin{proof}
For a join-prime $j$, the complement $X\setminus\uparrow j$ is an ideal: it is lower, and if $x,y\not\geq j$ then $x\vee y\not\geq j$ by join-primality.  Hence $K_F$, being a finite intersection of such ideals, is convex.  Under the representation $\Idp(P)^{\mathrm{op}}\cong\Up(\J(P))$, its complement on join-prime points is the finitely generated upper set $\uparrow F$, hence a compact element.  Thus $K_F$ is co-compact.  The two inclusions follow directly from~\eqref{eq:finite-residual-cover}.
\end{proof}

\begin{example}[Why finite residual covers fail outside the distributive case]\label{ex:finite-residual-fails}
Return to the infinite height-two lattice $P_\infty$ of \cref{ex:infinite-diamond}.  Put
\[
 B=\{0\},\qquad A=\{0,a_0\}.
\]
Since every element of $\Id(P_\infty)$ is dually compact, $A$ is compact in $\Id(P_\infty)^{\mathrm{op}}$, and therefore
\[
 A\ll_{\Id(P_\infty)^{\mathrm{op}}}B.
\]
However
\[
 R_B(a_n)=\uparrow a_n=\{a_n,1\},
\]
while
\[
 P_\infty\setminus A=\{1\}\cup\{a_n:n\neq0\}.
\]
No finite union of these residuals covers $P_\infty\setminus A$.  Thus the finite residual formula of \cref{thm:finite-residual-waybelow} is genuinely a consequence of the distributive finite-support structure and does not follow from DRC alone.
\end{example}

\section{Stability and global behavior}\label{sec:stability}

The DRC class has useful closure properties, but it is not a finitary algebraic class.

\subsection{Retracts}

\begin{proposition}[Retract stability]\label{prop:retract}
Let $Q$ be a retract of a join-semilattice $P$: there are join-homomorphisms
\[
 e:Q\to P,
 \qquad
 r:P\to Q,
 \qquad
 r\circ e=\operatorname{id}_Q.
\]
If $P$ satisfies DRC, then $Q$ satisfies DRC.
\end{proposition}

\begin{proof}
Inverse image gives maps
\[
 r^{-1}:\Id(Q)^{\mathrm{op}}\to\Id(P)^{\mathrm{op}},
 \qquad
 e^{-1}:\Id(P)^{\mathrm{op}}\to\Id(Q)^{\mathrm{op}}.
\]
They preserve filtered suprema in the opposite orders because inverse image preserves arbitrary intersections.  Moreover
\[
 e^{-1}r^{-1}=(r\circ e)^{-1}=\operatorname{id}.
\]
Thus $\Id(Q)^{\mathrm{op}}$ is a Scott-continuous retract of $\Id(P)^{\mathrm{op}}$.  Continuous dcpos are closed under Scott-continuous retracts, so \cref{thm:DRC-characterization} gives the result.
\end{proof}

\subsection{Ideal subsemilattices}

\begin{proposition}[Convex heredity]\label{prop:ideal-sub}
Let $P$ satisfy DRC and let $Q\in\Id(P)$ be nonempty.  Regarded as a join-subsemilattice, $Q$ also satisfies DRC.
\end{proposition}

\begin{proof}
The ideal lattice $\Id(Q)$ identifies with the principal interval
\[
 \{I\in\Id(P):I\subseteq Q\}.
\]
After reversing the order this is a principal upper interval of $\Id(P)^{\mathrm{op}}$.  Principal intervals of continuous lattices are continuous.  Apply \cref{thm:DRC-characterization}.
\end{proof}

For sober convex spaces, this says that convex subspaces determined by convex subsets inherit bi-algebraicity.

\subsection{Failure under quotients}

\begin{proposition}\label{prop:quotient-failure}
DRC is not preserved by surjective join-homomorphisms.
\end{proposition}

\begin{proof}
For a set $S$, let $F(S)$ be the free join-semilattice of nonempty finite subsets of $S$, with union as join.  Its ideal lattice is naturally isomorphic to the powerset lattice:
\[
 \Id(F(S))\cong\mathcal P(S),
\]
where $T\subseteq S$ corresponds to the ideal of nonempty finite subsets of $T$, and $T=\emptyset$ corresponds to the empty ideal.  Hence $F(S)$ satisfies DRC.

Every join-semilattice $Q$ is a surjective homomorphic image of $F(Q)$ under
\[
 \{q_1,\ldots,q_n\}\longmapsto q_1\vee\cdots\vee q_n.
\]
Taking $Q=\mathcal P(\mathbb N)$ and using \cref{ex:boolean-infinite} proves the assertion.
\end{proof}

\subsection{Failure under directed unions}

\begin{proposition}\label{prop:directed-union-failure}
DRC is not preserved by directed unions of join-subsemilattices.
\end{proposition}

\begin{proof}
Let $B=\mathcal P(\mathbb N)$ be the Boolean lattice from \cref{ex:boolean-infinite}.  Every finitely generated Boolean subalgebra of $B$ is finite and hence satisfies DRC.  These finite Boolean subalgebras form a directed family under inclusion, and their union is all of $B$, since each subset $A\subseteq\mathbb N$ belongs to the finite Boolean algebra generated by $A$.  Nevertheless $B$ fails DRC by \cref{ex:boolean-infinite}.
\end{proof}

\begin{corollary}
DRC cannot be characterized by any family of ordinary finitary identities or finitary quasi-identities in the language of join-semilattices.
\end{corollary}

\begin{proof}
Classes defined by finitary identities or quasi-identities are closed under directed unions of subalgebras.  Apply \cref{prop:directed-union-failure}.
\end{proof}

\begin{remark}
This global behavior explains why a purely finite join-cover condition is naturally sufficient but cannot be expected to characterize DRC in arbitrary non-distributive semilattices.  DRC controls the possibility of \emph{filtered escape} at an infinite limit rather than simply the number or size of finite minimal covers.
\end{remark}

\section{The resulting Hofmann--Mislove hierarchy}\label{sec:hierarchy}

For convenience we collect the principal conclusions in one statement.

\begin{theorem}[Main synthesis]\label{thm:main-synthesis}
Let $(X,\mathcal C)$ be a sober convex space and let $P=(X,\leq_{\mathcal C})$.  Then:
\begin{enumerate}[label=(\arabic*)]
\item The first convex Hofmann--Mislove correspondence gives an order isomorphism
\[
 \LCoc(X)
 \cong
 \Hfam(\mathcal C),
\]
where the right-hand side consists of the nonempty families which are Scott closed in $\mathcal C$ and Scott open in $\mathcal C^{\mathrm{op}}$.

\item The following conditions are equivalent:
\[
 \mathcal C^{\mathrm{op}}\text{ is continuous}
 \iff
 \mathcal C\text{ is bi-algebraic}
 \iff
 P\text{ satisfies DRC}.
\]

\item Under these equivalent conditions, the co-compact convex objects form the compact basis
\[
 \Kc(X)=\K(\mathcal C^{\mathrm{op}}),
\]
their system completion $\KSys(X)$ is an algebraic domain, and Convex Hofmann--Mislove II gives the geometric dual pair
\[
 {
 \mathcal C^{\mathrm{op}}
 \cong
 \OFilt(\KSys(X)),
 \qquad
 \KSys(X)
 \cong
 \OFilt(\mathcal C^{\mathrm{op}}).
 }
\]

\item Convex Hofmann--Mislove III is the resulting Lawson double-duality consequence
\[
 {
 \mathcal C^{\mathrm{op}}
 \cong
 \OFilt\bigl(\OFilt(\mathcal C^{\mathrm{op}})\bigr).
 }
\]

\item MCRP implies DRC, and the implication is strict in general.

\item If $P$ is a distributive $(\vee,0)$-semilattice, then DRC, MCRP, strong distributivity, and finite join-prime support are equivalent.  In this case the way-below relation of $\mathcal C^{\mathrm{op}}$ is described by the finite residual formula of \cref{thm:finite-residual-waybelow}.
\end{enumerate}
\end{theorem}

The results can be summarized in three Hofmann--Mislove levels, followed by a stronger finite-calculus regime.

\subsection*{Level I: sobriety and Convex HM I}

For every sober convex space,
\[
 {
 \LCoc(X)
 \cong
 \Hfam(\mathcal C)
 =
 \bigl(\SC(\mathcal C)\cap\SO(\mathcal C^{\mathrm{op}})\bigr)\setminus\{\emptyset\}.
 }
\]
The represented families need not be filters, and the represented lower co-compact subsets need not be convex.  The filter part is exactly the principal part generated by $\Kc(X)$.

\subsection*{Level II: DRC, co-compact systems, and Convex HM II}

For a sober convex space with specialization semilattice $P$,
\[
 {
 \mathcal C^{\mathrm{op}}\text{ continuous}
 \iff
 \mathcal C\text{ bi-algebraic}
 \iff
 P\text{ satisfies DRC}.
 }
\]
At exactly this level the compact basis $\Kc(X)$ generates the algebraic hyperspace $\KSys(X)$, and one has
\[
 {
 \mathcal C^{\mathrm{op}}
 \cong
 \OFilt(\KSys(X)),
 \qquad
 \KSys(X)
 \cong
 \OFilt(\mathcal C^{\mathrm{op}}).
 }
\]
This is the geometric convex realization of the Lawson dual pair.

\subsection*{Level III: Convex HM III and Lawson double duality}

Under the same equivalent DRC/bi-algebraicity conditions, the geometric dual pair of Level II yields
\[
 {
 \mathcal C^{\mathrm{op}}
 \cong
 \OFilt\bigl(\OFilt(\mathcal C^{\mathrm{op}})\bigr).
 }
\]
This is the Lawson double-duality consequence.  Its role in the present hierarchy is conceptually distinct from Level II: Level II constructs and identifies the geometric first dual $\KSys(X)$, whereas Level III forgets that geometric presentation and rewrites the duality entirely through the operator $\OFilt$.

\subsection*{Level IV: finite prime-support calculus}

If $P$ is a distributive $(\vee,0)$-semilattice, then
\[
 {
 \begin{aligned}
 \DRC
 &\iff \MCRP\\
 &\iff P\text{ strongly distributive}\\
 &\iff \text{every point has finite join-prime support}.
 \end{aligned}}
\]
Residuals are principal, and the way-below relation can be computed from finite families of two-point convex residuals.

This hierarchy separates four phenomena that are easy to conflate:
\begin{itemize}
\item the first convex Hofmann--Mislove representation, which requires only sobriety;
\item the second convex Hofmann--Mislove layer, whose exact threshold is DRC and whose content is the geometric dual pair built from $\KSys(X)$;
\item the third convex Hofmann--Mislove layer, which is the Lawson double-duality consequence obtained after identifying $\KSys(X)$ with $\OFilt(\mathcal C^{\mathrm{op}})$;
\item finite residual calculability, which requires substantially stronger structure and, in the distributive pointed setting, is equivalent to strong distributivity.
\end{itemize}

\section{Conclusions and further directions}\label{sec:conclusion}

We have developed a three-level Hofmann--Mislove framework for sober convex spaces based on the ideal representation of their specialization join-semilattices.

The first convex Hofmann--Mislove theorem identifies lower co-compact subsets with families of convex sets which are simultaneously Scott closed and dual-Scott open.  The finite Boolean example shows that these families need not be filters and that their represented subsets need not be convex.  Thus the first correspondence contains information which is absent from the classical filter-based formulation.  The filter-interface proposition isolates the precise overlap: those first-level families which are also filters of $\mathcal C^{\mathrm{op}}$ are exactly the principal families generated by co-compact convex objects.

The second convex Hofmann--Mislove theorem gives the higher layer a direct geometric form.  When $\mathcal C$ is bi-algebraic, the co-compact convex objects
\[
 \Kc(X)
\]
are exactly the compact elements of $\mathcal C^{\mathrm{op}}$.  Their directed lower systems form an algebraic domain $\KSys(X)$.  We proved
\[
 \mathcal C^{\mathrm{op}}
 \cong
 \OFilt(\KSys(X))
\]
and, in the dual direction,
\[
 \KSys(X)
 \cong
 \OFilt(\mathcal C^{\mathrm{op}}).
\]
Thus Convex HM II identifies the first dual geometrically rather than leaving it as an abstract filter domain.  The integer-chain example shows why systems, rather than single co-compact convex sets, are necessary in general.

Convex Hofmann--Mislove III is then obtained by combining the two directions of Convex HM II:
\[
 \mathcal C^{\mathrm{op}}
 \cong
 \OFilt\bigl(\OFilt(\mathcal C^{\mathrm{op}})\bigr).
\]
This third theorem is precisely the Lawson double-duality consequence.  Separating it from Convex HM II makes clear which part is the geometric convex construction and which part is inherited from classical continuous-lattice duality.

The residual characterization then identifies the exact internal threshold for the second and third levels.  Since the convex-set lattice of a sober convex space is automatically algebraic, continuity of its opposite is equivalent to bi-algebraicity and lower continuity.  The semilattice condition DRC translates this abstract requirement into compactness of the residuals $R_A(p)$ in the ideal-complement topology.  Thus DRC is precisely the specialization-semilattice condition under which both the geometric Convex HM II construction and its Lawson Convex HM III consequence are available.

The comparison with MCRP clarifies the role of finite minimal join covers.  MCRP implies DRC, but the infinite height-two example shows that infinitely many minimal branches may coexist with dual continuity.  What DRC prevents is not infinite branching itself, but the disappearance of all residual witnesses at a filtered limit.  The infinite Boolean example shows conversely that even perfect principal residual behavior is insufficient when nonprincipal ideals create an infinitary escape.

In distributive $(\vee,0)$-semilattices the situation rigidifies: dual continuity, DRC, MCRP, and strong distributivity coincide.  Every point then has finite join-prime support, residuals have least elements, and the way-below relation admits a finite convex residual formula.

Several directions remain natural.
\begin{enumerate}[label=(\arabic*)]
\item \textbf{Intrinsic structure of $\KSys(X)$.}  Study the Scott, Lawson, and possible convex structures carried by the co-compact system domain without reference to $\OFilt(\mathcal C^{\mathrm{op}})$.
\item \textbf{Functoriality of Convex HM II and HM III.}  Determine the natural morphisms for which $X\mapsto\Kc(X)$ and $X\mapsto\KSys(X)$ become functorial, Convex HM II becomes a natural duality statement, and the induced HM-III double-duality isomorphism is natural.
\item \textbf{When are all systems principal?}  Characterize those bi-algebraic sober convex spaces for which every member of $\KSys(X)$ is principal, so that the first dual can be represented by single co-compact convex objects rather than systems.
\item \textbf{Non-distributive intermediate classes.}  Determine natural classes strictly between distributive semilattices and arbitrary join-semilattices in which DRC admits a simpler cover-theoretic description.
\item \textbf{Join-semidistributive structures.}  Clarify the precise interaction between DRC and canonical/minimal join-cover theory in join-semidistributive lattices.
\item \textbf{Lattice-valued variants.}  Extend residual compactness, $\KSys(X)$, and the three convex Hofmann--Mislove levels to $L$-convex or many-valued convex structures.
\end{enumerate}

\section*{Acknowledgements}
The author thanks colleagues and collaborators for helpful discussions.  This paragraph may be replaced by the appropriate acknowledgements in the final version.

\end{document}